\documentclass[11pt,reqno]{amsart}
\usepackage{graphicx}
\usepackage{indentfirst,csquotes}

\usepackage{amssymb,amsthm,amsmath}
\usepackage[all]{xy}
\usepackage{xcolor,paralist,hyperref,fancyhdr}
\newtheorem{theorem}{Theorem}[section]
\newtheorem{definition}[theorem]{Definition}
\newtheorem{lemma}[theorem]{Lemma}
\newtheorem{proposition}[theorem]{Proposition}
\newtheorem{corollary}[theorem]{Corollary}

\theoremstyle{remark}
\newtheorem{remark}[theorem]{Remark}
\newtheorem{example}[theorem]{Example}

\newcommand{\C}{{\mathbb{C}}}
\newcommand{\Z}{{\mathbb{Z}}}
\newcommand{\Q}{{\mathbb{Q}}}
\newcommand{\HH}{\mathbb{H}}
\newcommand{\IH}{\operatorname{IH}}
\newcommand{\R}{{\mathbb{R}}}
\newcommand{\N}{\mathbb{N}}
\newcommand{\PP}{\mathbb{P}}
\newcommand{\CP}{\C\PP}
\renewcommand{\L}{\mathbb{L}}
\newcommand{\cS}{\mathcal{S}}
\newcommand{\cF}{\mathcal{F}}

\newcommand{\IC}{\operatorname{IC}}

\newcommand{\rk}{\operatorname{rk}}
\newcommand{\supp}{\operatorname{supp}}
\newcommand{\wh}{\widehat}
\newcommand{\wt}{\widetilde}

\newcommand{\pr}{\mathrm{pr}}
\newcommand{\aff}{\mathrm{aff}}
\renewcommand{\o}{o}

\newcommand{\cL}{\mathcal{L}}

\begin{document}
\title{Twisted intersection cohomology of arrangement Schubert varieties} 
\author{Tom Braden}
\address{Department of Mathematics and Statistics\\University of Massachusetts, Amherst, USA}
\email{braden@umass.edu}
\author{Shuo Lin}
\address{School of Information Engineering, Fujian Business University, Fuzhou, China}
\email{shuolin@outlook.com}
\date{\today}


\begin{abstract}
We consider the intersection cohomology $\IH(Y(V);\cL)$ of the arrangement Schubert variety $Y(V)$ of a linear space $V \subset \C^E$, with coefficients in a rank one local system $\cL$ on the complement of the corresponding central hyperplane arrangement in $V$.  Under mild hypotheses on the arrangement and local system, we show that there is an algorithm to compute the dimensions of these groups, provided that one can compute the compactly supported intersection cohomology of $V$ and its slices at flats with coefficients in $\cL$.  We show how to carry out this computation for generic central arrangements as well as for local systems where only two hyperplanes have non-trivial monodromy.  In all of the cases we can calculate, the result only depends on the underlying matroid and the monodromies around each hyperplane.
\end{abstract} 

\maketitle

\bigskip

\section{Introduction}

Let $E$ be a finite set, and let $V$ be a finite-dimensional vector subspace of $\C^E$ which is not contained in any coordinate hyperplane.  Associated to $V$ is the loopless matroid $M = M(V)$, whose lattice of flats $\L(M)$ consists of all sets of the form
\[F_v := \{i\in E \mid v_i = 0\}\]
for $v\in V$.
The closure $Y = Y(V)$ of $V$ inside the product $(\C\PP^1)^E$ of projective lines is known as the \textbf{arrangement Schubert variety} associated to $V$.  Relations between the geometry of $Y$ and the combinatorics of the matroid $M$ have been explored by a number of authors; see \cite{AB,BHMPW,PXY} for example.

One such relation involves a stratification of $Y$.  The action of the additive group $(V,+)$ on itself extends to $Y$, and induces a stratification
of $Y$ into finitely many orbits $S^F$ indexed by flats $F$ of $M$.  The largest stratum is $S^E = V$ and the smallest is $S^\varnothing = \{\infty,\dots,\infty\}$.  In general the strata are determined by which coordinates are allowed to be $\infty$, and a stratum $S^F$ is isomorphic to an affine space $\C^{\rk(F)}$ with dimension the rank of $F$.\footnote{The analogy between this decomposition into affine spaces and the Bruhat decomposition of a Schubert variety motivated the term ``arrangement Schubert variety".}

Using this stratification, Proudfoot, Xu and Young showed that the intersection cohomology of $Y$ depends only on the matroid $M$ \cite{PXY}.  They defined the Z-polynomial $Z_M(t)$ to be the Poincar\'e polynomial (in $t^{1/2})$ of $\IH(Y,\Q)$.  Similarly, the local intersection cohomology of $Y$ at the smallest stratum $S^\varnothing$ only depends on $M$; its Poincar\'e polynomial (again in $t^{1/2}$) is the \textbf{matroid Kazhdan-Lusztig polynomial} $P_M(t)$, which was introduced in \cite{EPW}.

These polynomials are uniquely determined by the following properties:
\begin{enumerate}
    \item[(a)] If $E = \varnothing$, then $Z_M(t) = P_M(t) = 1$,
    \item[(b)] if $E \neq \varnothing$ (since $M$ is loopless, this is the same as $\rk M > 0$), then 
    \[\deg P_M(t) < (\rk M)/2,\]
    \item[(c)] $Z_M(t) = \sum_{F} t^{\rk F}P_{M_F}(t)$, and
    \item[(d)] $Z_M(t) = t^{\rk M}Z_M(t^{-1})$.    
\end{enumerate}
Here $M_F$ is the matroid obtained from $M$ by contracting $F$.  The map $G \mapsto G \cup F$ defines a  bijection between flats of
$\L(M_F)$ and the interval $[F,E]$ in $\L(M)$.

The properties (a)-(d) all reflect facts about the geometry of $Y$.  Property (a) holds because $Y$ is a point when $E = \varnothing$; property (d) is a consequence of Poincar\'e--Verdier duality for intersection cohomology of proper varieties; property (b) follows from the degree restriction for stalks of intersection cohomology; and property (c) comes from isomorphisms
\begin{equation} \label{eqn:splitting isom}
  \IH^\bullet(Y;\Q) \cong \bigoplus_F \HH^\bullet_c(\IC(Y;\Q)|_{S^F}) 
\end{equation}
and
\begin{equation} \label{eqn:local product formula}
  \HH^\bullet_c(\IC(Y;\Q)|_{S^F}) \cong H^\bullet_c(S^F;\Q) \otimes \HH^\bullet(\IC(Y_F;\Q)|_{(\infty,\dots,\infty)}),  
\end{equation}
where $Y_F=Y(V_F)$ is the variety constructed in the same way as $Y$, but starting from the embedding of $V_F= \{v\in V \mid v_i = 0 \;\mbox{for all}\; i \in F\}$ in $\C^{E\setminus F}$.  Note that the matroid of this embedding is $M_F$.

The isomorphism \eqref{eqn:splitting isom} holds because the long exact sequences arising from restricting the intersection complex to closed unions of strata split into short exact sequences. The isomorphism \eqref{eqn:local product formula} holds because the embedding of $Y_F$ into $Y$ is transverse to the stratification and sends $(\infty,\dots,\infty)$ to a point of $S^F$, so the IC stalk of $Y$ at a point of $S^F$ is isomorphic to the IC stalk of $Y_F$ at its most singular point.

\subsection{Twisted IH of arrangement Schubert varieties} In this paper, we generalize this setup to study the intersection cohomology of $Y$ with coefficients in a rank one local system. The open stratum $V = S^E$ is contractible, so it doesn't support non-trivial local systems.  But there is a smaller open set which does, namely the set $U = V\cap (\C^*)^E$, which is the complement of a central arrangement of hyperplanes in $V$, with one hyperplane $V_D$ for each rank $1$ flat $D \in \L^1(M)$, cut out by the equation $x_i = 0$ for any $i\in D$.

Given a rank one local system $\cL$ on $U$, the monodromy around the hyperplane $V_D$ is multiplication by a number $\alpha(D) \in \C^*$, and the local system is determined by the resulting function \[\alpha = \alpha_\cL \colon \L^1(M) \to \C^\times.\]  We consider polynomials $Z_{V,\cL}(v)$ and $P_{V,\cL}(v)$ which are the Poincar\'e polynomials (in $v = t^{1/2}$) of the intersection cohomology 
$\IH^\bullet(Y;\cL)$ and the local intersection cohomology $\HH^\bullet(\IC^\bullet(Y;\cL)|_{(\infty,\dots,\infty)})$, respectively.  In the case where all $\alpha(D) = 1$, so the local system $\cL$ is trivial, we recover the polynomials $Z_M(v^2)$ and $P_M(v^2)$.

\begin{remark}
Note that, when the local system $\cL$ is not trivial, these intersection cohomology groups do not always vanish in odd degrees.  Furthermore, we do not know in general whether these groups are matroidal, meaning that they depend only on the matroid $M(V)$ together with the numbers $\alpha(D)$, and not on the choice of $V$.    
\end{remark}

Our main results give analogs of properties (a)-(d) above in the twisted coefficient case.  
Property (a) generalizes to our setting with no conditions, since when $E =\varnothing$ the local system $\cL$ is necessarily trivial.  Property (b) also holds with no conditions, since the degree restriction for stalks of intersection cohomology is valid for any local system.

To state our analog of property (c) we need to define one more polynomial.  Let $A_{V,\cL}(v)$ be the Poincar\'e polynomial of $\IH^\bullet_c(V;\cL)$, the compactly supported intersection cohomology of $V$ with coefficients in $\cL$.  
\begin{theorem}\label{thm:Intro main thm}
    Suppose that the monodromies $\alpha_\cL(D)$ are all roots of unity.  Then 
    \[Z_{V,\cL}(v) = \sum_{F} A_{V^F,\cL^F}(v)P_{V_F,\cL_F}(v).\]
\end{theorem}
In this formula, $V^F \cong V/V_F$ is the subspace of $\C^F$ which is the image of $V$ under the projection $\C^E \to \C^F$.  The matroid of this subspace is the restriction $M(V^F) = M^F$ of $M$ to $F$, whose flats are the flats of $M$ which are contained in $F$.  The ``tangential" local system $\cL^F$ is given by restricting $\alpha_\cL$ to $\L^1(M^F) \subset \L^1(M)$, and the ``normal" local system $\cL_F$ is given by 
\[\alpha_{\cL_F}(D) = \prod_{\substack{D' \in \L^1(M)\\D'\subset D}} \alpha_\cL(D')\]
for any $D \in \L^1(M_F)$.

If the local system $\cL$ is trivial, so all $\alpha_\cL(D) = 1$, then $\IH^\bullet_c(V;\cL) = H^\bullet_c(V;\C)$, and so $A_{V,\cL}(v) = v^{2\dim V}$.  Thus Theorem \ref{thm:Intro main thm} agrees with property (c) for the polynomials $P_M(t)$ and $Z_M(t)$ (with $t = v^2$). 

Just as in the case of a trivial local system, Theorem \ref{thm:Intro main thm} follows from two statements about the topology of $Y$.  First, Theorem \ref{thm:splitting} says that the long exact sequences in twisted intersection cohomology induced by a filtration by closed unions of strata $S^F$ split into short exact sequences.  We prove this by adapting an argument of Kirwan \cite{Kir} about intersection cohomology of a projective variety with a $\C^*$ action to the case of local system coefficients.  We use the action of $\C^*$ on $Y$ induced from scalar multiplication on $V$.  Note that it is essential that this action preserves the arrangement in $V$ and the complement $U$.  In fact, if we generalized our construction to the closure of an affine subspace $V + v_0$ of $\C^E$, so the open set $U$ is a complement of a non-central hyperplane arrangement, then the long exact sequences can fail to split.

The splitting result shows that $Z_{V,\cL}(v)$ is a sum of terms, one for each stratum $S^F$.  The second ingredient needed to complete the proof of Theorem \ref{thm:Intro main thm} is Theorem \ref{thm:local tensor}, which identifies the contribution for the stratum $S^F$  with a product of a ``tangential" factor $A_{V^F,\cL^F}(v)$ and a ``normal" factor $P_{V_F,\cL_F}(v)$.
This comes from the K\"unneth theorem for intersection cohomology, applied to a neighborhood of the unique $\C^*$-fixed point $o_F$ in $S^F$.  Here we must use a neighborhood in the analytic topology, not the Zariski topology.  In Section \ref{sec:stratifications}, we construct a stratified homeomorphism between a sufficiently small neighborhood of $o_F$ and the product of $V^F$ endowed with its arrangement stratification and an affine neighborhood of $Y(V_F)$ around its most singular point, so that the local system pulls back under this homeomorphism to the external product $\cL^F \boxtimes \cL_F$.  

We do not know if the palindromicity property (d) holds for general $V$ and $\cL$, but it is easy to establish in certain special cases.
\begin{proposition}
    If all monodromies $\alpha_\cL(D)$ are in  $\{+1,-1\}$, or if $V$ is the complexification of a real subspace $V_\R \subset \R^E$, then 
    \[Z_{V,\cL}(v) = v^{2\rk M}Z_{V,\cL}(v^{-1}).\]
\end{proposition} 
The proposition follows from the fact that $\IC(Y;\cL)$ is Poincar\'e--Verdier dual (up to a shift) to $\IC(Y;\cL^\vee)$, where $\cL^\vee$ is the dual local system, with monodromies $\alpha_{\cL^\vee}(D) = \alpha_\cL(D)^{-1}$ for $D \in \L^1(M)$.  In particular we always have $Z_{V,\cL}(v) = v^{2\rk M}Z_{V,\cL^\vee}(v^{-1})$, for any $V$ and $\cL$.   If all monodromies of $\cL$ are $\pm 1$, then $\cL^\vee \cong \cL$ and the result follows.  On the other hand, if $V$ is the complexification of a real vector space, then complex conjugation defines a homeomorphism $\omega\colon Y \to Y$ which preserves $V$ and $U$, and we have an isomorphism $\omega^*\cL \cong \cL^\vee$ of local systems.  It follows that $\IC(Y;\cL^\vee) \cong \omega^*\IC(Y;\cL)$, and so $\IC(Y;\cL)$ and $\IC(Y;\cL^\vee)$ have isomorphic hypercohomology. 

\subsection{Twisted IH of an arrangement} Putting these results together, we see that if the monodromies of $\cL$ are all $\pm 1$, or if they are roots of unity and $V$ is the complexification of a real subspace, and if in addition the polynomials $A_{V^F,\cL^F}(v)$ are known for all flats $F$, then Theorem \ref{thm:Intro main thm} gives an inductive procedure to compute $P_{V,\cL}(v)$ and $Z_{V,\cL}(v)$. 

Computing $A_{V,\cL}(v)$ seems to be challenging in general.  Cohen \cite{Cohen93} described a finite-dimensional chain complex whose cohomology is isomorphic to $\IH^\bullet(V;\cL)$; the compactly supported intersection cohomology can then be recovered by Verdier duality.  But Cohen only showed how to compute this complex when the arrangement is generic, meaning that all intersections of hyperplanes have normal crossings.  Since we only consider central arrangements, this only covers the trivial case of a Boolean arrangement.

Section \ref{sec:IH(V;L)} presents some simple results which make it possible to compute the polynomials $A_{V,\cL}(v)$ in a few cases.  First, any hyperplanes with trivial monodromy can be ignored (Proposition \ref{prop:drop trivial hyperplanes}).  Second, $A_{V,\cL}(v)$ vanishes if the product $\prod_{D\in \L^1(M)} \alpha_\cL(D)$ of the monodromies around all of the hyperplanes is not one (Lemma \ref{lem:total monodromy}), or if the arrangement is Boolean and $\cL$ has non-trivial monodromy around at least one hyperplane (Corollary \ref{cor:one essential coloop}).  

Finally, Proposition \ref{prop:generic central IH(V)} computes $A_{V,\cL}(v)$ when the arrangement in $V$ is \textbf{generic central}, meaning that the intersection of any $k$ distinct hyperplanes has codimension $k$ in $V$ for $k \le n$.  
This is equivalent to the condition that $M(V)$ is a uniform matroid.  This computation is based on a result of Hattori \cite{Hattori} giving the cohomology of a rank one local system supported on the complement of an arrangement of affine hyperplanes in generic position.  

\subsection{Calculations}
In Section 5 we give some example calculations of the polynomials $P_{V,\cL}(t)$ and $Z_{V,\cL}(t)$.  For simplicity we restrict to local systems all of whose monodromies are in $\{+1,-1\}$.  

Our first calculation is for a generic central arrangement of codimension 1, or in other words a subspace $V_n\subset \C^n$ whose matroid is the uniform matroid $U_{n-1,n}$.  For $k+\ell=n$, we consider the local system $\cL_{k,\ell}$ with $k$ monodromies equal to $1$ and $\ell$ monodromies equal to $-1$, and   
let $P_{k,\ell}(v) = P_{V_n,\cL_{k,\ell}}(v)$, $Z_{k,\ell}(v) = Z_{V_n,\cL_{k,\ell}}(v)$.  We prove the following somewhat surprising recurrence (see Theorem \ref{thm:codim 1 shift}):
\[P_{k,\ell+2}(v) = v^2P_{k,\ell}(v),\; 
    Z_{k,\ell+2}(v) = v^2Z_{k,\ell}(v)\]
if $k+\ell \ge 2$. When $\ell$ is odd we have $P_{k,\ell}(v) = Z_{k,\ell}(v)=0$.   When $k \ge 2$ and $\ell$ is even our recurrence shows that $P_{k,\ell}(v)$ and $Z_{k,\ell}(v)$ are $v^\ell$ times $P_{k,0}(v)$ and $Z_{k,0}(v)$, respectively, which are the ordinary untwisted Kazhdan-Lusztig and Z-polynomials of $U_{k-1,k}$.  Simple formulas were found for these polynomials when $k\ge 2$ in \cite{PWY,PXY}, and computing the cases $k=0,1$ separately, we get complete formulas for all of the twisted polynomials $P_{k,\ell}(v)$, $Z_{k,\ell(v)}$; see Theorem \ref{thm:complete cod 1 uniform}.  One important feature of these polynomials is that they contain only even powers of $v$, showing that the twisted intersection cohomology vanishes in odd degrees in this case.

We also consider generic central arrangements of higher codimension, corresponding to uniform matroids of higher corank.   Unlike the corank one case, the polynomials $P_{V,\cL}(v)$ and $Z_{V,\cL}(v)$ can have odd powers of $v$, and there is no simple relation between the polynomials for different ranks.  Theorem \ref{thm:general codim, 2 relevant hyperplanes} gives closed expressions for the polynomials when there are two hyperplanes with monodromy $-1$ and all other monodromies are trivial.

Finally, we consider a class of local systems, which we call \textbf{amenable}, with the property that for all of the polynomials $A_{V,\cL}(v)$ which must be computed, either the local system is trivial or the hyperplanes with nontrivial monodromy intersect with normal crossings.  In this case the recurrence of Theorem \ref{thm:Intro main thm} is the same as in the untwisted case, except the sum for the Z-polynomial is over a subset of flats which we call \textbf{relevant} flats.  The resulting polynomials are matroidal and lie in $\N[v^2]$.  Any local system where exactly two hyperplanes have monodromy $-1$ and the rest are trivial is amenable, and we compute our polynomials for such a local system on the braid arrangements of ranks up to $7$.

\section{Twisted IH of an arrangement}\label{sec:IH(V;L)}

\subsection{Stratification by flats}\label{sec:strat of V}
We continue with the setup and notation from the introduction: we take a vector subspace $V \subset \C^E$, not contained in any coordinate subspace.  For $i\in E$, we let $V_i \subset V$ be the hyperplane given by setting the $i$th coordinate to zero, and for a subset $I\subset E$ we put 
$V_I := \bigcap_{i \in I} V_i$.  Then if $M = M(V)$ is the matroid associated to $V$, the correspondence $F \mapsto V_F$ is an order-reversing bijection between $\L(M)$ and the set of all distinct subspaces $V_I$.  Note that $V_E = \{0\}$, so the hyperplanes $V_i$ form an essential central arrangement in $V$.

There is a natural stratification of $V$ such each $V_F$ is a union of strata: for $F \in \L(M)$, let $S_F := V_F \setminus \bigcup_{G > F} V_G$.  In particular, $U = S_\varnothing = V \setminus \bigcup_i V_i$ is the complement of the union of the hyperplanes.  The correspondence $F \mapsto S_F$ is order-reversing: we have $S_F \subset \overline{S_G}$ if and only if $G\le F$.  

Recall that we define $V^F$ to be the image of $V$ under the projection $\C^E \to \C^F$, so $V^F \cong V/V_F$.  We can construct a normal slice to the stratum $S_F$ at a point $p\in S_F$ in the following way.  Let $W\subset V$ be a complementary subspace to $V_F$, and take a ball $B$ around $p$ in $p+W$, small enough that it does not intersect any hyperplanes $V_i$, $i\notin F$.  Then $B$ is the desired normal slice, and it is stratified homeomorphic to the arrangement associated to the inclusion  $V^F \subset\C^F$, whose matroid is the restriction $M^F$.

\subsection{Hyperplanes with trivial monodromy}
Let $\cL$ be a rank $1$ local system of $\C$-vector spaces on $U$.  It is determined by its monodromy function
\[\alpha_\cL\colon \L^1(M) \to \C^\times,\]
where for $D \in \L^1(M)$ the monodromy of $\cL$ around the 
 hyperplane $V_D$ is multiplication by $\alpha_\cL(D)$.  Since $V_D = V_i$ for any $i \in D$, we will also write $\alpha_\cL(i) = \alpha_\cL(D)$ when it is convenient.

Our first step in computing $\IH(V,\cL)$ is to remove the hyperplanes $V_D$ for which $\alpha_\cL(D) = 1$, i.e.\ the monodromy around $V_D$ is trivial.  
Define the \textbf{support} of $\cL$ to be
\[\wh{E} = \supp \cL = \supp \alpha_\cL = \{i\in E\mid \alpha_\cL(i)\ne 1\};\]
it is a union of rank one flats.

Let $\wh V$ be the image of $V$ under the projection $\C^E \to \C^{\wh E}$. 
If $V_{\wh E} = 0$, then ${\wh V} \cong V$, and the arrangement in ${\wh E}$ is obtained from the arrangement in $V$ by removing the hyperplanes not in ${\wh E}$.  In the general case we have $\wh V \cong V/V_{\wh E}$. 

The matroid of $\wh V$ with respect to its natural inclusion into $\C^{\wh E}$ is the restriction $\wh M = M|_{\wh E}$.  Note that ${\wh E}$ may not be a flat of $M$, and more generally flats of $\wh M$ may not be flats of $M$.  However, we have a rank-preserving inclusion $\L(\wh M) \to \L(M)$ sending $F \in \L({\wh M})$ to its closure $\overline{F} \in \L(M)$.  It is the identity on rank one flats, and we define ${{\wh \cL}}$ to be the local system on the arrangement complement ${{\wh U}}\subset \wh V$ whose monodromy 
is given by restricting the monodromy of $\cL$, or in other words
\[\alpha_{\wh\cL} = \alpha_\cL|_{\L^1(\wh M)}.\]

\begin{proposition}\label{prop:drop trivial hyperplanes}
     Let $k = \rk M - \rk \wh M$.  Then there are isomorphisms $\IH^i_c(V,\cL) \cong \IH^{i-2k}_c(\wh V, \wh \cL)$, and so $A_{V,\cL}(v) = v^{2k}A_{\wh V,\wh\cL}(v)$.
\end{proposition}
\begin{proof}
    Let $\pi\colon V \to \wh V$ be the projection map.  Then $U\subset \pi^{-1}(\wh U)$, and the restriction of $\pi^*\wh \cL$ to $U$ is isomorphic to $\cL$.  The stratification invariance of intersection cohomology \cite[\S4.1]{GM} implies that
    \[\IH^\bullet_c(V,\cL) \cong \IH^\bullet_c(V,\pi^*\wh\cL).\]
    Let $W$ be the kernel of $\pi$.  Choosing a section of $\pi$ gives an isomorphism $V \cong W \times \wh V$, which restricts to a homeomorphism $\pi^{-1}(\wh U) \cong W \times \wh U$.  With respect to this homeomorphism the local system $\pi^*\wh\cL$ is identified with $\underline{\C}_W \boxtimes \wh\cL$, so by the K\"unneth formula for intersection cohomology we have
    \[\IH^\bullet_c(V, \pi^*\wh\cL) \cong \IH^\bullet_c(W)\otimes \IH^\bullet_c(\wh V, \wh \cL).\]
    Since $\IH^\bullet_c(W) \cong \C[-2k]$, the result follows.
\end{proof}

\subsection{Cleanness}
For a stratum $S_F\subset V$, we let $i_F\colon S_F\to V$ be the inclusion.
\begin{definition}
    We say that $\IC^\bullet(V,\cL)$ is \textbf{clean} at a stratum $S_F$ (or just that $\cL$ is clean at $S_F$) if 
    \[i_F^*\IC(V,\cL) = i_F^!\IC(V,\cL) = 0.\]
\end{definition}

Note that if $\cL$ is clean at the smallest stratum $S_E = \{0\}$, then by the contracting lemma
we have    \[\IH^\bullet(V,\cL) = 0 \;\mbox{and}\;\IH_c^\bullet(V,\cL)=0.\]

\begin{lemma}\label{lem:cleanness}
    Let $W \subset V$ be an open union of strata, and suppose that $\cL$ is clean at all strata $S_F\subset W \setminus U$.  If $j\colon U \to W$ is the inclusion, then the adjunction maps
    \[j_!\cL \cong j_!j^!\IC(W,\cL) \to \IC(W,\cL) \to j_*j^*\IC(W,\cL) \cong j_*\cL\]
    are isomorphisms.  As a result, we have isomorphisms
    \[\IH^\bullet(W,\cL) \cong H^\bullet(U,\cL),\;\; \IH_c^\bullet(W,\cL)\cong H^\bullet_c(U,\cL).\]    
\end{lemma}
\begin{proof}
    Let $i\colon W\setminus U \to U$ be the inclusion.  We have a distinguished triangle
    \[j_!j^!\IC(W,\cL) \to \IC(W,\cL) \to i_*i^*\IC(W,\cL) \stackrel{[1]}{\to},\]
    and $i_F^*\IC(W,\cL) = 0$ for all $S_F\subset W\setminus U$ implies that $i^*\IC(W,\cL) =0$.  It follows that $j_!j^!\IC(W,\cL) \to \IC(W,\cL)$ is an isomorphism.  The other isomorphism follows dually.
\end{proof}

In this section we give two sufficient criteria for cleanness.  Both are matroidal, in the sense that their hypotheses can be checked just from the matroid $M(V)$ and the monodromy $\alpha_\cL$.

\begin{lemma}\label{lem:total monodromy}
    Suppose that $a_F := \prod_{D\in \L^1(M^F)} \alpha_\cL(D)$ is not $1$.  Then $\cL$ is clean at $S_F$.
\end{lemma}

\begin{proof}
    By restricting to a normal slice we are reduced to considering the case $F = E$.  Let $j\colon V \setminus \{0\} \to V$ be the inclusion.  We have a distinguished triangle
    \[i^!_E\IC(V,\cL) \to i^*_E\IC(V,\cL) \to i^*_Ej_*j^*\IC(V,\cL) \stackrel{[1]}{\longrightarrow},\]
    and the degree restrictions on stalks and costalks of intersection cohomology imply that the map on hypercohomology $\HH^\bullet(i^!_E\IC(V,\cL))\to \HH^\bullet(i^*_E\IC(V,\cL))$ vanishes.  It follows that $\cL$ is clean at $S_E = \{0\}$ if and only if
    \[\HH^\bullet(i^*_Ej_*j^*\IC(V,\cL)) \cong \HH^\bullet(j_*j^*\IC(V,\cL)) \cong \HH^\bullet(\IC(V\setminus\{0\},\cL))\]
    is zero.  

    Consider the quotient map $\pi\colon V\setminus \{0\} \to \PP V $; it is a fiber bundle with fiber $\C^*$.  A generator of the fundamental group of a fiber is a loop of the form $\theta \mapsto e^{i\theta}p$.  If $p \in U$ this loop goes once around each hyperplane, so the monodromy of $\cL$ around this loop is $a = \prod_{D\in \L^1(M)} \alpha_\cL(D)$.  
    
    Let $W$ be the complement of a hyperplane in $V$, and let $V' = \pi(W)$ be the corresponding affine open subset of $\PP V$.
    Then we have a trivialization $\phi\colon W = \pi^{-1}(V')\stackrel{\sim}\longrightarrow V' \times \C^*$, and 
     we get an isomorphism $\phi_*\cL \cong \cL'\boxtimes \cL_a$, where
     $\cL'$ is a local system on $\pi(U)\subset V'$ and $\cL_a$ is a rank one local system on $\C^*$ with monodromy $a$ around $0$.  The K\"unneth formula for intersection cohomology implies that 
    \[\phi_*\left(\IC(V\setminus\{0\},\cL)|_{W}\right) \cong \IC(V',\cL')\boxtimes\cL_a.\]
    Since $\pi|_W = \pi_1\circ \phi$, where $\pi_1\colon V'\times \C^* \to V'$ is projection on the first factor, we have 
    \[\left(\pi_*\IC(V\setminus\{0\},\cL)\right)|_{V'} \cong \IC(V',\cL')\otimes R\Gamma(\cL_a),\]
    using \cite[Proposition 2.9.1]{Achar}, for instance.  But since $a \ne 1$, the cohomology of $\cL_a$ vanishes, and so $\left(\pi_*\IC(V\setminus\{0\},\cL)\right)|_{V'}=0$.  
    Thus $\pi_*\IC(V\setminus \{0\},\cL)$ vanishes on open sets covering $\PP V$,  
      and so $\HH^\bullet(\IC(V\setminus\{0\},\cL)) = 0$, as desired. 
\end{proof}

For the second result, suppose that $M$ decomposes as a direct sum $M = M_1 \oplus M_2$.  This means that
there is a partition $E = E_1 \sqcup E_2$ so that, if $M_i = M|_{E_i}$, then  
\[\L(M) = \{F_1\sqcup F_2 \mid F_1\in \L(M_1), F_2\in \L(M_2)\}.\]
\begin{lemma}\label{lemma:product is clean}
    For $F_1\in \cL^1(M_1)$, if $\prod_{D\in \L^1(M|_{F_1})} \alpha_\cL(D) \ne 1$,
    then $\cL$ is clean at $S_F$ for any flat $F = F_1\sqcup F_2$, $F_2\in \L^1(M_2)$.  
\end{lemma}
\begin{proof}
The product decomposition of $M$ implies that there is a decomposition $V = V_1\times V_2 \subset \C^{E_1} \times \C^{E_2} =  \C^E$,  where $V_i = V \cap \C^{E_i}$.  Furthermore, the arrangement complement $U$ is a product $U_1 \times U_2$, and $\cL \cong \cL_1 \boxtimes \cL_2$, where $\cL_i$ is the local system on $U_i$ with monodromy $\alpha_\cL|_{\L^1(M_i)}$.

By K\"unneth, we have 
    \[\IC(V,\cL) \cong \IC(V_1,\cL_1)\boxtimes\IC(V_2,\cL_2).\]
    Since $S_F = S_{F_1}\times S_{F_2}$, we have 
    \[i_F^*\IC(V,\cL)\cong i^*_{F_1}\IC(V_1,\cL_1) \boxtimes i^*_{F_2}\IC(V_2,\cL_2),\]
    and since Lemma \ref{lem:total monodromy} implies that $\cL_1$ is clean at $S_{F_1}$, we see that $i_F^*\IC(V,\cL) = 0$.  The argument that $i_F^!\IC(V,\cL) = 0$ is similar.
\end{proof}

\begin{corollary}\label{cor:one essential coloop}
    Suppose that there is a flat $D\in \L^1(\wh{M})$ such that the join
    of all $D'\in \L^1(\wh{M})$, $D\ne D'$ is not the maximal flat $\wh E$.  (In particular, this holds when $\L(\wh M)$ is a Boolean lattice of positive rank.)  Then $\cL$ is clean at $S_E$, and in particular
    $A_{V,\cL}(v) = 0$.
\end{corollary}

\subsection{Local computation}
If the results of the previous section do not apply to show that a stratum is clean, then we must look more closely at the way the intersection complex extends across strata.  For simplicity we will only consider extending across the smallest flat $S_E = \{0\}$; similar results hold for extending across larger strata, but if multiple strata are not clean the interactions can be complex.   

\begin{proposition}\label{prop:local IH from link}
    We have
    \[\IH^k_c(V,\cL) \cong 
    \begin{cases}
         \IH^{k-1}(V\setminus \{0\}, \cL), & \text{if $k>d$},\\
         0 & \text{otherwise}.
    \end{cases}\]
\end{proposition}
\begin{proof}
        Deligne's construction of the intersection complex $\IC = \IC(V,\cL)$ gives a distinguished triangle
    \[\IC = \tau_{\le d-1}j_*j^*\IC \to j_*j^*\IC \to \tau_{\ge d}\IC \stackrel{[1]}{\longrightarrow} ...,\]
    and since $i^!_Ej_* = 0$, we get an isomorphism 
    \[i^!_E\IC \cong (i^!_E \tau_{\ge d}\IC)[-1] \cong (i_E^*\tau_{\ge d}\IC)[-1]\cong (\tau_{\ge d}i_E^*\IC)[-1]\]
    Here the second isomorphism holds because $j^*\tau_{\ge d}(\IC) = 0$.
    
    If $\pi_E\colon V \to V_E = \{0\}$ is the projection, the contracting lemma gives isomorphisms $i_E^*\cong (\pi_E)_*$, $i_E^! \cong (\pi_E)_!$, valid on complexes constructible with respect to a $\C^*$-invariant stratification. Together with the isomorphism of the previous paragraph, this gives isomorphisms
    \begin{align*}
        \IH_c^\bullet(V,\cL) & \cong \HH^\bullet((\pi_E)_!\IC) \\
        & \cong \HH^\bullet(i_E^!\IC) \\
        & \cong \HH^\bullet(\tau_{\ge d}i_E^*\IC)[-1]\\
        & \cong \HH^\bullet(\tau_{\ge d}(\pi_E)_*\IC)[-1]\\
        & \cong \left[\IH^\bullet(V\setminus\{0\},\cL)\right]_{\ge d} [-1], 
    \end{align*}
    where $[\cdot]_{\ge d}$ indicates the truncation of a graded vector space to the terms in degree $\ge d$.
\end{proof}
We assume that the product $a = \prod_{D\in \L^1(M)} a_\cL(D) = 1$, since otherwise $\cL$ is clean at $S_E$ and $H_c^\bullet(V,\cL) = H^\bullet(V,\cL) =0$ by Lemma \ref{lem:total monodromy}.  Then $\cL$ has trivial monodromy on the fibers of the projection $\pi\colon V\setminus \{0\} \to \PP V$, and so $\cL \cong \pi^*\cL'$ for some local system on $U' = \pi(U)$.  

Fix a rank $1$ flat $D \in \L^1(M)$, let $W = V\setminus V_D$ be the complement of the corresponding hyperplane, and let $V'= \pi(W)$ be the corresponding open subset of $\PP V$.  It an affine space isomorphic via $\pi$ to a parallel translation of $V_D$, and the hyperplanes $V_{D'}$, $D'\ne D$ project to a non-central arrangement in $V'$.  As in the proof of Lemma \ref{lem:cleanness}, there is a trivialization $\pi\colon W \stackrel{\sim}{\longrightarrow} V'\times \C^*$ of $\pi|_W$.  

\begin{proposition}\label{prop:away from clean hyperplane}
    Suppose that $\cL$ is clean at $S_F$ for every flat $F \ge D$, $F \ne E$.  Then there is an isomorphism $$\IH^\bullet(V\setminus \{0\},\cL) \cong \IH^\bullet(V',\cL')\otimes H^\bullet(\C^*,\C).$$
\end{proposition}
\begin{proof}
    Our hypothesis says that $\cL$ is clean at all strata $S_F\subset V_D \setminus \{0\}$, and so Lemma \ref{lem:cleanness} gives an isomorphism $\IH^\bullet(V\setminus \{0\},\cL) \cong \IH^\bullet(W, \cL)$. Using the trivialization $\phi$ and the fact that $\cL$ is trivial on the fibers of $\pi$, we get
    \[\IH^\bullet(W, \cL) \cong \IH^\bullet(V'\times \C^*, \cL\boxtimes \underline{\C}_{\C^*}) \cong
    \IH^\bullet(V', \cL')\otimes H^\bullet(\C^*,\C)\]
    as desired.
\end{proof}

\subsection{Generic central arrangements}   
In this section, we restrict to the case where the arrangement in $V$ is \textbf{generic central}, which means that $\dim V_J = \max(\dim V - |J|,0)$ for all $J\subset E$.  This is equivalent to saying that $M = M(V)$ is a uniform matroid, so every $J\subset E$ with $|J|< \rk M$ is a flat.

Under this hypothesis, the following proposition determines the polynomial $A_{V,\cL}$ for any rank one local system $\cL$.  
\begin{proposition}\label{prop:generic central IH(V)}
    Suppose that the arrangement in $V$ is generic central. Let $d = \dim V$, let $\ell$ be the number of $D \in \L^1(M)$ such that $\alpha_\cL(D)\ne 1$, and let $a = \prod_D \alpha_\cL(D)$ be the product of the monodromies of $\cL$.  Then 
    \begin{itemize}
        \item if $\ell = 0$, then $A_{V,\cL}(v) = v^{2d}$,
        \item if $a \ne 1$ or $0 < \ell \le d$, then $A_{V,\cL}(v) = 0$, and
        \item if $\ell > d$ and $a = 1$, then $A_{V,\cL}(v) = \binom{\ell-2}{d-1}v^{d + 1}$. 
    \end{itemize}
\end{proposition}
\begin{proof}
    If $\ell = 0$, then $\cL$ is the trivial local system $\underline{\C}_U$, so $\IH^\bullet_c(V,\cL)$ is the compactly supported cohomology of $V$, which is $\C$ in degree $2\dim V$ and zero in all other degrees.  When $a \ne 1$ the statement follows from Lemma \ref{lem:total monodromy}, while if $0< \ell\le d$ it follows from Corollary \ref{cor:one essential coloop}.

    Finally, suppose that $\ell > d$ and $a = 1$.  Since the arrangement is generic central, we have $V_{\wh E} = 0$, and so Proposition \ref{prop:drop trivial hyperplanes} gives an isomorphism $\IH^\bullet_c(V,\cL) \cong \IH^\bullet_c(\wh V,\wh{\cL})$.  This means that it is enough to prove our result in the case where $\ell = |\L^1(M)|$, i.e.\ every the monodromy around every hyperplane is nontrivial.

    For any proper flat $F \in \L(M)$, $F \ne E$, the restriction $M^F$ is is Boolean, and since we are assuming the monodromy around every hyperplane is non-trivial, \ref{lemma:product is clean} implies that $\cL$ is clean at $S_F$ for every flat $F \ne E$. By Lemma \ref{lem:cleanness}, we have an isomorphism
    \[\IH^\bullet(V\setminus\{0\},\cL) \cong H^\bullet(U,\cL).\]
    
    The projection $\pi\colon V\setminus \{0\} \to \PP V$ can be trivialized over the complement of any hyperplane, and in particular we have an isomorphism 
    $U \cong U' \times \C^*$,
    where $U' = \pi(U)$. 
    Under this isomorphism the local system $\cL$ is sent to $\cL' \boxtimes \underline{\C}_{\C^*}$, where the monodromy around $\C^*$ is trivial because $a = 1$, similarly to the proof of Lemma \ref{lem:total monodromy}.  So we have 
    $H^\bullet(U,\cL) \cong H^\bullet(U',\cL')\otimes H^\bullet(\C^*,\C)$.

    The set $U'$ is the complement of an arrangement of $\ell-1$ hyperplanes in general position in 
    an affine space of dimension $d - 1$.  Here general position means that the intersection of $k$ hyperplanes always has codimension $k$ or is empty if $k > d-1$.  Since the local system $\cL'$ has non-trivial monodromy around each hyperplane \cite{Hattori} implies that $H^k(U',\cL')$ vanishes for $k \ne d-1$, and 
    \[\dim H^{d-1}(U',\cL') = \sum_{i=d}^{\ell-1} (-1)^{i-d}\binom{\ell-1}{i} = \binom{\ell-2}{d-1}.\]
    Thus $H^\bullet(U,\cL)$ has dimension $\binom{\ell-2}{d-1}$ in degrees $d-1$ and $d$, and vanishes in all other degrees.  The result follows.
\end{proof}

\subsection{A more complicated example}
Although our techniques do not allow us to compute $\IH_c^\bullet(V,\cL)$ in all cases, we can push these results a little further, as the following example illustrates.  
Consider the rank $3$ braid arrangement in $\C^4$ given by hyperplanes $x_i=x_j$, $1 \le i < j\le 4$.  Its matroid is the graphic matroid for the complete graph $K_4$.  After taking the quotient by $\C\cdot(1,1,1,1)$ to get an essential arrangement and changing coordinates, we get the arrangement in $V\cong \C^3$ with hyperplanes defined by the linear forms $x$, $y$, $z$, $x+y$, $y+z$, $x+y+z$.  

Let $\cL$ be the local system whose monodromy is $-1$ around all six hyperplanes.
Then $\cL$ is clean at $S_F$ for all $\varnothing < F <  E$.  For rank one flats this is just the fact that the monodromy around every hyperplane is non-trivial.  So let $F$ be a rank two flat.  There are two possibilities.  Either $M^F$ is a rank two Boolean matroid, in which case the cleanness follows from Corollary \ref{cor:one essential coloop}, or else there are three rank one flats in $M^F$, in which case the cleanness follows from Lemma \ref{lem:total monodromy}. 

Thus we can apply Proposition \ref{prop:away from clean hyperplane} with any hyperplane $D$.  For instance, we can take the affine hyperplane $V' = \{z = -1\} \subset V$, with hyperplanes $x = 0$, $y = 0$, $x = 1$, $y = 1$ and $x+y =1$.  Then we have a local system $\cL'$ on the complement $U'$ of these hyperplanes with monodromy $-1$ around each hyperplane.  The proposition gives
\[\IH^\bullet(V\setminus \{0\},\cL) \cong \IH^\bullet(V',\cL')\otimes H^\bullet(\C^*) \cong H^\bullet(U',\cL') \otimes H^\bullet(\C^*).\]
  This is not a generic arrangement, but we can compute the cohomology of $\cL'$ by hand. The projection $\pi_y$ onto the coordinate $y$ makes $U'$ into a fiber bundle over $\C\setminus \{0,1\}$ with fiber $\C$ minus three points.  The cohomology of a fiber with coefficients in $\cL'$ is two-dimensional in degree $1$ and zero in all other degrees, so $(\pi_y)_*\cL'$ is a rank two local system on $\C\setminus \{0,1\}$ placed in degree $1$.  One can check that the monodromy of this local system is multiplication by $-1$ around both $0$ and $1$, and so $H^k(U',\cL')$ is two-dimensional if $k=2$ and zero in all other degrees.

  Applying Proposition \ref{prop:local IH from link}, we obtain
  $\IH^k_c(V,\cL) \cong \C^2$ if $k=4$ and is zero otherwise.  So we have \[A_{V,\cL}(v) = 2v^4.\]

\section{Geometry and stratifications of the arrangement Schubert variety}\label{sec:stratifications}
We now turn from the geometry of $V$ and its hyperplane arrangement to the geometry of the arrangement Schubert variety $Y$, the closure of $V \subset \C^E$ inside $(\C\PP^1)^E$.  In particular, we will describe two stratifications of $Y$, a coarse stratification by affine spaces and a fine stratification that refines each coarse stratum with the stratification induced by an arrangement.

To introduce these stratifications, it is useful to consider two actions on $Y$.  The right action of the additive group $(\C,+)$ on itself extends to an action on $\C\PP^1$ by the rule $\infty + a = \infty$ for any $a\in \C$, and the resulting action of $(\C^E,+)$ on $(\C\PP^1)^E$ restricts to an action of $(V,+)$ which preserves $Y$.
Second, the multiplicative action of $\C^*$ on $V$ by homotheties extends to an action on $Y$, which we will also notate multiplicatively.

\subsection{The coarse stratification}
The coarse stratification on $Y$ is the stratification by orbits of the additive action of $V$.  There are finitely many such orbits, and they are indexed by flats $F\in \L(M)$.   For any $I\subset E$, we define
\[S^I := \{y\in Y\mid y_i \ne \infty \iff i\in I\}.\]
In particular we have $S^E = V$.
Clearly $Y$ is the disjoint union of $S^I$ over all $I\subset E$, but in fact  $S^I = \varnothing$ if $I$ is not a flat (see \cite[Lemma 7.5]{PXY}, for instance), so we have
\[Y = \coprod_{F\in \L(M)} S^F.\]
The subvariety $S^F$ is preserved by the actions of $(V,+)$ and $\C^*$, and it has a unique $\C^*$-fixed point $\o_F$, whose $i$th coordinate is $0$ if $i\in F$ and $\infty$ if $i \notin F$.

For any flat $F\in \L(M)$, define 
\[\Omega_F = \coprod_{G \ge F} S^G = \{y\in Y \mid y_i \ne \infty\; \text{for all}\; i\in F\}.\]  It is a Zariski neighborhood of $S^F$ in $Y$.
Consider the map $\pi_F\colon \Omega_F \to (\C\PP^1)^E$ defined by $\pi_F(p)=q$, where $q_i = p_i$ if $i \in F$ and $q_i = \infty$ if $i\notin F$.  It is equivariant for the action of $(V,+)$.
\begin{lemma}
    Take any $F\in \L(M)$.  Then $\pi_F(V) = \pi_F(\Omega_F) = S^F$, so in particular $S^F$ is nonempty.  It is an orbit of the additive action of $V$, isomorphic to $V^F \cong V/V_F$.
\end{lemma}
\begin{proof}
    To show that $\pi_F(V) \subset S^F$, take any $p\in V$, and take a vector $v$ in the stratum $S_F \subset V$, meaning that $v_i = 0$ if and only if $i \in F$.  It follows that
    \[\lim_{t\to \infty} (p+tv) = \pi_F(p),\]
    and since this limit is clearly in $Y$, we see that $\pi_F(p) \in S^F$.  On the other hand, $\Omega_F$ is the closure of $V$ in $\C^F \times (\C\PP^1)^{E \setminus F}$, and $\pi_F(V) = V^F \times \{\infty\}^{E\setminus F}$ is closed in $\Omega_F$, so we have
    \[S^F = \pi_F(S^F) \subset \pi_F(\Omega_F) \subset \overline{\pi_F(V)} = \pi_F(V).\]
    Thus we must have $\pi_F(V) = \pi_F(\Omega_F) = S^F$.  It follows that $(V,+)$ acts transitively on $S^F$, and that $S^F$ is isomorphic to $V^F$.
\end{proof}
\begin{remark}
Since the subvarieties $S^F$ are orbits for the action of $(V,+)$, they give a good stratification of $Y$, which we call the \textbf{coarse stratification}, and denote $\cS_c$.  This means that if $j$ is a locally closed inclusion of unions of strata, the pushforward and pullback functors $j_*, j_!, j^*, j^!$ preserve $\cS_c$-constructibility.
\end{remark}
\begin{remark}
    The isomorphism $S^F \cong V^F$ is equivariant both for the action of $(V,+)$ and for the action of $\C^*$.
\end{remark}

\begin{corollary}
    The closure $\overline{S^F}$ is isomorphic to the arrangement Schubert variety $Y^F$ associated to the inclusion $V^F \subset \C^F$.  Under this isomorphism the stratum $S^G \subset Y^F$ is sent to the stratum with the same name in $Y$, for any $G \le F$.
\end{corollary}

\begin{lemma}
    The projection $\pr_{E\setminus F}\colon (\CP^1)^E \to (\CP^1)^{E\setminus F}$ sends 
    $\pi_F^{-1}(\o_F)$ isomorphically onto $Y_F$, the arrangement Schubert variety associated to the inclusion $V_F\subset \C^{E\setminus F}$.  This isomorphism respects the stratifications: for any $G\ge F$ we have $$\pr_{E\setminus F}(S^G\cap\pi^{-1}(\o_F)) = S^{G\setminus F} \subset Y_F.$$
\end{lemma}
\begin{proof}
    If $S^G$ is a stratum which is not in $\Omega_F$, then $F \not\le G$, so there is an index $i\in F$ which is not in $G$. Points $p \in S^G$ have $p_i = \infty$ while points of $\pi_F^{-1}(\o_F)$ have $i$th coordinate zero, so we have 
    \[\pi_F^{-1}(\o_F) = \{y\in Y \mid y_i = 0 \;\text{for all}\;i\in F\},\]
    and in particular $\pi_F^{-1}(\o_F)$ is closed in $Y$.  Since $\pi_F^{-1}(\o_F)\cap V = V_F$, we conclude that $\overline{V_F} \subset \pi_F^{-1}(\o_F)$.  It is clear that $\pr_{E\setminus F}$ induces an isomorphism of $\overline{V_F}$ (the closure of $V_F$ in $Y$) and $Y_F$ (the closure of $V_F$ in $\C^{E\setminus F}$).  To see that $\pi_F^{-1}(\o_F) \subset \overline{V_F}$, take any $G\ge F$, and note that the equivariance of $\pi$ implies that its restriction to $S^G$ can be identified with the natural quotient map $V/V^G \to V/V^F$.  Thus $\pi_F^{-1}(\o_F)\cap S^G$ is an affine space of dimension $\rk G - \rk F$, which is equal to the dimension of the stratum $S^{G-F}$ of $Y_F$.  
\end{proof}
From now on we will abuse notation and let $Y_F$ denote the isomorphic subvariety $\pi^{-1}(\o_F) \subset Y$.
The following result shows that this subvariety and the projection $\pi=\pi_F\colon \Omega_F\to S^F$ provide a normal slice and a local product structure near $S^F$.  
\begin{proposition}\label{prop:coarse product structure}
 There is an isomorphism $\Theta_F\colon Y_F\times S^F \to \Omega_F$ such that 
     $\Theta_F(S^{G\setminus F} \times S^F) = S^G$ for any $G \ge F$.
\end{proposition}
\begin{proof}
    Choose a subspace $W\subset V$ complementary to $V_F$.  Then $\pi_F$ restricts to an isomorphism $W\cong S^F$; let $\sigma\colon S^F \to W$ be its inverse.  We define $\Theta_F$ by $\Theta_F(a, b) = a + \sigma(b)$.
    The inverse map $\Omega_F \to Y_F\times S^F$ is given by 
    \[y\mapsto (y - \sigma(\pi_F(y)), \pi_F(y)).\qedhere\]
\end{proof}

\subsection{The fine stratification}
In order to study intersection cohomology with coefficients in a local system on the arrangement complement $U = S_\varnothing$, we need a finer stratification of $Y$ which refines the stratification $\{S^F\}$ and which includes the strata $S_G$ of $V$ induced by the arrangement.  

For flats $F\le G$, we define
\[S^G_F = \{y\in Y\mid y_i=0\; \text{if and only if}\; i\in F,\; y_i = \infty \; \text{if and only if}\; i\notin G\}. \]
We call the resulting decomposition of $Y$ the \textbf{fine stratification}, and denote it by $\cS$.  In particular $S^E_F$ is the stratum $S_F\subset V$ from Section \ref{sec:strat of V}, and $S^E_\varnothing$ is the arrangement complement $U \subset V$.  More generally, under the isomorphism $S^G\cong V^G =V/V_G$, the decomposition $S^G = \coprod_{F\le G} S^G_F$ is identified with the stratification induced by the arrangement for the inclusion $V^G \subset \C^{E\setminus G}$.  

The closure relations among the strata are given by 
\[S^G_F \subset \overline{S^{G'}_{F'}} \iff F' \le F \le G \le G'.\]
For any flat $F$, the union of fine strata $S^G_{G'}$ for $F \le G' \le G$ is the subvariety $Y_F$, endowed with its fine stratification. 

The union \[Y^\aff = \bigcup_{G\in \L(M)} S^G_\varnothing = \{y\in Y \mid y_i \ne 0 \;\text{for all}\; i\in E\}\] is an affine open neighborhood of $S^\varnothing = \{\o_\varnothing\}$ in $Y$.  It was referred to as the \textbf{reciprocal plane} in \cite{EPW}; it is the closure of the image of $V$ under the birational map $(z_i)_{i\in E} \mapsto (z_i^{-1})_{i\in E}$.  More generally,
\[Y_F^\aff = \bigcup_{G\ge F} S^G_F\]
is the affine neighborhood of the smallest stratum of $Y_F$.
\subsection{Local product structure}
With the fine stratification, it is no longer the case that the Zariski neighborhood $\Omega_F$ of $S^F$ is stratified isomorphic to a product of $S^F$ and the slice $Y_F$.  However, the following result gives a stratified product structure in a neighborhood of the fixed point $\o_F$ for the complex or classical topology.  For positive constants $\delta$ and $K$, consider balls
\[N = N_K = \{y\in Y_F\mid |y_i|>K \;\text{for all}\; i \in E\setminus F\}\]
and
\[N' = N'_\delta = \{y \in S^F \mid |y_i|<\delta \;\text{for all}\; i \in F\}.\]
The neighborhood $N$ only meets the fine strata $S^G_F$ of $Y_F$, where $G \ge F$, and since $N'$ is contained in $S^F$, it only meets the fine strata $S^F_H$ for $H \le F$.  

The open sets $N$, $N'$ are contracted onto $\o_F$ by the $\C^*$ action (for $N'$) or its inverse (for $N$).  Since the $\C^*$-action preserves the fine stratification,
    there are stratified homeomorphisms
    \[\eta\colon Y_F^\aff \to N,\; \eta'\colon S^F \to N'\]
such that $y$ and $\eta(y)$ are in the same $\C^*$-orbit for any $y\in Y_F$, and $z$ and $\eta'(z)$ are in the same $\C^*$-orbit for any $z\in S^F$.  Furthermore, we can assume that $\eta$ is the identity on points $y$ where $|y_i|>2K$ for $i\in E\setminus G$, and $\eta'$ is the identity on points where $|y_i|<\delta/2$ for $i\in F$.

\begin{theorem}\label{thm:fine local product structure}
    For any $K > 0$ there is a $\delta>0$ so that the restriction 
    \[\Theta_F' = \Theta_F \circ (\eta \times \eta') \colon Y^\aff_F \times S^F \to \Omega_F\]
 is a stratified homeomorphism onto a neighborhood of $\o_F$ in $\Omega_F$.  It sends
   $S_F^G \times S^F_H$ into $S^G_H$.
\end{theorem}
\begin{proof} Since $\Theta_F$ is a homeomorphism of $Y_F\times S^F$ to $\Omega_F$, 
    $\Theta'_F$ is a homeomorphism from $Y_F^\aff \times S^F$ to a neighborhood of $\o_F$ in $\Omega_F$.  
    As in the proof of Proposition \ref{prop:coarse product structure}, we take a complementary subspace $W$ to $V_F$ in $V$ and let $\sigma \colon S_F \to W$ denote the inverse of $\pi_F|_{W}$.  Since $\sigma$ is continuous and $\sigma(\o_F)= 0$, we can choose $\delta$ so that $|\sigma(b)_j| < K$ for all $b\in N'$ and all $j\in E$.
    
    If we take $G\ge F$ and a point $a \in S^G_F \cap N$, we have
    \begin{align*}
        a_i = 0 \quad & i \in F,\\
        K < |a_i| < \infty \quad & i \in G \setminus F, \text{and}\\
        a_i = \infty \quad & i \notin G.
    \end{align*}
    And for $b\in S^F_H \cap N'$ we have
    \begin{align*}
        0 < |\sigma(b)_j| < K \quad & i \notin H, \text{and}\\
        \sigma(b)_j = 0 \quad & i \in H.
    \end{align*}
    It follows that the $i$th coordinate of $\Theta_F(a,b) = a+\sigma(b)$ is zero for $i\in H$, nonzero but finite for $i\in G \setminus H$, and $\infty$ for $i\notin G$. Thus $\Theta_F(a,b)$ is in $S^G_H$, as desired.
\end{proof}

\begin{remark}
    Theorem \ref{thm:fine local product structure} implies that the fine stratification is good.  The restriction of the fine stratification of $Y_F$ to $Y_F^\aff$ is the same as the coarse stratification, and the stratification of $S^F$ is the stratification induced by an arrangement, so we have already seen that these stratifications are good.  Thus Theorem \ref{thm:fine local product structure} shows that the stratification is good at points in the image of $\Theta'_F$.  A point $p\in S^G_F$ may not be in this image, but because the multiplicative action contracts $N$ to $\o_F$, there is a $t\in \C^*$ so that $t\cdot p$ is in the image.  Since the fine stratification is invariant under the multiplicative action, this implies that the stratification is good in a neighborhood of $p$. 
\end{remark}

\subsection{Local systems and the local product structure}
We can use the local product structure provided by Theorem \ref{thm:fine local product structure} to compute the intersection cohomology sheaf $\IC(Y,\cL)$ in a neighborhood
of $\o_F$.  In order to do this, we need to understand the pullback of the local system $\cL$ by $\Theta'_F$, which will be a local system on \[(\Theta'_F)^{-1}(U) = S^E_F \times S^F_\varnothing.\]  Since $\cL$ is a rank one local system, the monodromy representation of $\pi_1(U)$ factors through the abelianizations, so it is enough to consider the induced map on homology:
\[(\Theta'_F)_*\colon H_1(S^E_F;\Z) \oplus H_1(S^F_\varnothing;\Z) \to H_1(U;\Z).\]
The homology $H_1(U;\Z)$ is free abelian with generators $\beta_D$ indexed by rank one flats $D\in \L^1(M)$.  The generator $\beta_D$ can be represented by a small loop
\[\theta \mapsto p+\varepsilon e^{\sqrt{-1}\theta}v,\]
where $p\in S^E_D$, $v\in S^E_\varnothing$, and $\varepsilon$ is chosen small enough that $\varepsilon |v_i| < p_i$ for all $i\notin D$.

Similarly, $H_1(S^E_F;\Z)$ is free abelian with basis $\beta'_C$, $C \in \L^1(M_F)$ and 
$H_1(S^F_\varnothing;\Z)$ is free abelian with basis $\beta''_D$, $D\in \L^1(M^F)$.
\begin{proposition}\label{prop:local product H_1}
     The homomorphism $(\Theta'_F)_*$ is given by
     \[(\Theta'_F)_*(\beta'_C,0) = \sum_{\substack{D\in \L^1(M)\\D\subset C}} \beta_D\]
     and
     \[(\Theta'_F)_*(0,\beta''_D) = \beta_D.\]
\end{proposition}
\begin{proof}
    Let us prove the first formula.  Take $C\in \L^1(M_F)$, so the corresponding flat of $M$ is $C\cup F$.  The class $\beta'_C$ is represented by a loop of the form $\theta\mapsto p+\varepsilon e^{\sqrt{-1}\theta}v$, where $p \in S^E_{C\cup F}$, $v\in S^E_F$, and $\varepsilon$ is small enough that $\varepsilon|v_i| < |p_i|$ for all $i\notin C\cup F$.  
    
    Scaling this loop by the $\C^*$ action, we can assume that it lies in the region where $\eta$ is the identity.  Then fixing a point $q \in S^F_\varnothing \cap N'$, we see that $(\Theta'_F)_*(\beta'_C,0)$ is represented by the loop
    \[\theta \mapsto \gamma(\theta) = p+\varepsilon e^{\sqrt{-1}\theta}v + \sigma(q).\]
    To compute this element in $H_1(U,\Z)$, we look at its projection $\pi_i\circ\gamma$ on the $i$th coordinate for each $i$.  If $i\in F$, then $v_i = 0$, so the $i$th projection of the loop is constant.  If $i\notin F$, then $|p_i+\varepsilon e^{\sqrt{-1}\theta}v_i|>2K$ for all $\theta$ and $|\sigma(q)_i| < K$, so $\pi_i\circ \gamma$ represents the same class in $H_1(\C^*,\Z)\cong \Z$ as $p_i+\varepsilon e^{\sqrt{-1}\theta}v_i$ does.  If $i\in C$, then $p_i=0$ and this loop represents $1\in H_1(\C^*;\Z)$, and if $i\notin C\cup F$, then the fact that $\varepsilon|v_i| < |p_i|$ implies that this loop represents the zero class.  This completes the proof of the first formula.

    For the second formula, take $D\in \L^1(M^F)$.  The class $\beta''_D \in H_1(S^F_\varnothing;\Z)$ is represented by a loop
    \[\theta \mapsto q + \varepsilon e^{\sqrt{-1}\theta}v,\]
    where $q\in S^F_D$, $v\in S^E_\varnothing$, and $\varepsilon$ is small enough that 
    $\varepsilon|v_i| < q_i$ for all $i\in F \setminus D$. Scaling if necessary, we an assume that this loop lies in the region where $\eta'$ is the identity. 
    Fixing a point $p \in S^E_F$, we see that $(\Theta'_F)_*(0,\beta''_D)$ is represented by a loop
    \[\theta\mapsto \eta(p) + \sigma(q+\varepsilon e^{\sqrt{-1}\theta}v) = \eta(p)+\sigma(q) + \varepsilon e^{\sqrt{-1}\theta} \sigma\pi_F(v).\]
    If $i\notin F$, then $|\eta(p)_i| > K$ while $|\pi_i(\sigma(q+\varepsilon e^{\sqrt{-1}\theta}v))| < K$ for all $\theta$, so this loop is zero in $H_1(\C^*;\Z)$.  If $i\in F\setminus D$, then $\eta(p)_i = 0$, but $\sigma(q)_i = q_i$ and $\sigma\pi_F(v)_i = v_i$, so the fact that $\varepsilon|v_i| < q_i$ again implies that this loop is zero.  Finally, if $i\in D$ we have $p_i$ and $q_i$ are both zero but $v_i\ne 0$, and so the loop represents $1$ in $H_1(\C^*;\Z)$.   
\end{proof}
\begin{corollary}\label{cor:local system tensor}
    For a rank one local system $\cL$ on $U$, we have an isomorphism
    \[(\Theta'_F)^*\IC(Y;\cL) \cong \IC(Y^\aff_F;\cL_F) \boxtimes \IC(S^F;\cL^F),\]
    where $\cL_F$ is a rank one local system on $S^E_F$ with monodromy
    \[\alpha_{\cL_F}(C) = \prod_{\substack{D\in \L^1(M)\\D\subset C}} \alpha_{\cL}(D)\] and $\cL^F$ is the rank one local system on $S^F_\varnothing$ with monodromy
    $\alpha_{\cL^F} = \alpha_\cL|_{\L^1(M^F)}$.
\end{corollary}
\begin{proof}
    Let $\cF =(\Theta'_F)^*\IC(Y;\cL)$.  Since $\Theta'_F$ is an open inclusion, $\cF$ is an intersection complex.  It follows immediately from Proposition \ref{prop:local product H_1} that the restriction of $\cF$ to $S^E_F\times S^F_\varnothing$ is isomorphic to $\cL^F\boxtimes \cL_F$, and so we have 
    $\cF \cong \IC(Y^\aff_F \times S^F;\cL^F\boxtimes \cL_F)$.  The result now follows from the K\"unneth theorem for intersection cohomology (\cite[Proposition 6.3]{GM}, or rather its proof).
\end{proof}

\section{The main formula}
\subsection{Additivity of $\IH$ for the coarse stratification}

For any $0 \le k \le d$, let $S(k)$ be the union of all strata $S^F$ for $F$ a flat of corank $k$, so it is a variety of pure dimension $d-k$.  Then we have a filtration $Y(0) \subset Y(1) \subset \dots \subset Y$ by open sets, where
\[Y(k) = S(0)\cup S(1) \cup \dots\cup S(k).\]
If $i \colon S(k) \to Y(k)$ and $j\colon Y(k-1) \to Y(k)$ are the inclusions,
then applying hypercohomology with compact support to the distinguished triangle
\[j_!j^!\IC(Y(k);\cL) \to \IC(Y(k);\cL) \to i_*i^*\IC(Y(k);\cL) \stackrel{[1]}{\longrightarrow}\]
gives a long exact sequence
\begin{equation}\label{eqn:LES}
    \IH_c^\bullet(Y(k-1);\cL) \to \IH_c^\bullet(Y(k);\cL) \to \HH_c^\bullet(\IC(Y;\cL)|_{S(k)}) \to \dots.
\end{equation}

\begin{theorem}\label{thm:splitting}
    Suppose that every monodromy $\alpha_\cL(D)$ is a root of unity.  Then the connecting homomorphisms in the sequence \eqref{eqn:LES} vanish, so it splits into short exact sequences.  Furthermore, there is a non-canonical isomorphism of graded vector spaces
    \begin{equation}\label{eqn:splitting}
        \IH^\bullet(Y;\cL) \cong \bigoplus_{F\in \L(M)} \HH_c^\bullet(\IC(Y;\cL)|_{S^F}).
    \end{equation}
\end{theorem}

\begin{proof}
    To show that the long exact sequence splits it is enough to show that the maps $\IH_c^\bullet(Y(k-1);\cL) \to \IH_c^\bullet(Y(k);\cL)$ are all injective, or dually, that the restriction maps
    $\IH^\bullet(Y(k);\cL) \to \IH^\bullet(Y(k-1);\cL)$ are all surjective.
    
    Pick an integer $N>0$ so that $\alpha_\cL(D)^N = 1$ for all $D\in \L^1(M)$.  Consider the map 
    \[\varphi\colon (\CP^1)^E \to (\CP^1)^E\]
    which applies the $N$th power map $[z:w] \mapsto [z^N,w^N]$ to each coordinate.  
    We let $Y_N = \varphi^{-1}(Y)$.   We put our standard action of $\C^*$ on the source of $\varphi$ and $N$ times this action on the target, so that $\varphi$ is a $\C^*$-equivariant map, which restricts to an equivariant map $Y_N \to Y$.  (Note that although this changes the action on $Y$, it does not change the orbits or attracting sets, which are the only properties we have used.)   

    Let $\pi\colon \wt Y \to Y_N$ be an equivariant resolution of singularities.  
    The Decomposition Theorem \cite{BBD} implies that $\varphi_*\pi_*\underline{\C}_{\wt Y}$ is isomorphic to a direct sum of shifted intersection complexes of subvarieties of $Y$, possibly with local system coefficients.  We will show that one such summand is $\IC(Y;\cL)$.  

    Over the open torus $T=(\C^*)^E$, $\varphi$ is an $N^{|E|}$-sheeted covering map.  It follows that $\varphi^{-1}(U)$ is smooth, and so the resolution $\pi$ is an isomorphism over $\varphi^{-1}(U)$.  Thus the restriction
    $(\varphi_*\pi_*\underline{\C}_{\wt Y})|_{U}$ is a local system, isomorphic to the restriction of $\varphi_*\underline{\C}_T$.  But it is easy to see that $\varphi_*\underline{\C}_T$ splits as a direct sum of rank one local systems whose monodromies are $N$th roots of unity, and that all such local systems are summands. It follows immediately that $\cL$ is a direct summand of $(\varphi_*\pi_*\underline{\C}_{\wt Y})|_{U}$, and so $\IC(Y;\cL)$ is a direct summand of $\varphi_*\pi_*\underline{\C}_{\wt Y}$, as claimed.

    Take a projection $\varphi_*\pi_*\underline{\C}_{\wt Y} \to \IC(Y;\cL)$.  By the naturality of restriction on hypercohomology, we get a commutative square
    
\[\xymatrix{H^\bullet(\wt{Y}(k);\C)  \cong \HH^\bullet(Y(k), \varphi_*\pi_*\underline{\C}_{\wt Y}) \ar[r]\ar@<8ex>[d] & \IH^\bullet(Y(k);\cL)\ar[d]\\
H^\bullet(\wt{Y}(k-1);\C)  \cong \HH^\bullet(Y(k-1), \varphi_*\pi_*\underline{\C}_{\wt Y}) \ar[r] & \IH^\bullet(Y(k-1);\cL),
}\]
where we put $\wt{Y}(k) = (\varphi \circ \pi)^{-1}(Y(k))$.
The horizontal maps in the square are surjections because they arise from projection onto a direct summand.  So to show $\IH^\bullet(Y(k);\cL) \to \IH^\bullet(Y(k-1);\cL)$ is surjective, it is enough to show that the restriction $H^\bullet(\wt{Y}(k);\C) \to H^\bullet(\wt{Y}(k-1);\C)$ is surjective.  But this follows from \cite[Lemma 1.12]{Kir}, because $\wt{Y}$ is a smooth projective variety with a $\C^*$ action, and the sets $\wt{Y}(k)$ are open unions of attracting sets for the action, since the same is true of the sets $Y(k)$.

    This completes the proof that the long exact sequence \eqref{eqn:LES} splits. The isomorphism \eqref{eqn:splitting} follows by induction, since $S(k)$ is the disjoint union of strata $S^F$ over flats $F \in \L^{d-k}(M)$, which gives an isomorphism
    \[\HH_c^\bullet(\IC(Y;\cL)|_{S(k)}) \cong \bigoplus_{F\in \L^{d-k}(M)} \HH_c^\bullet(\IC(Y;\cL)|_{S^F}).\qedhere \]
\end{proof}

\subsection{Tensor product formula for local contribution}
Theorem \ref{thm:splitting} implies, when the monodromies of $\cL$ are roots of unity, that the intersection cohomology of $Y$ with coefficients in $\cL$ is a sum of contributions from each stratum.  In this section we use the local tensor product structure of intersection cohomology (Corollary \ref{cor:local system tensor}) to express this contribution as a tensor product of a contribution from the stratum and a contribution from the normal slice to the stratum.  Since the stratum is a vector space stratified by an arrangement and the normal slice is a smaller variety of the same type, this allows inductive computations of $\IH(Y;\cL)$.  

In this section we do not need to make assumptions on the monodromy of $\cL$.
\begin{theorem}\label{thm:local tensor}
    We have an isomorphism
    \[\HH^\bullet_c(\IC(Y;\cL)|_{S^F}) \cong \IH^\bullet(Y^\aff_F;\cL_F) \otimes \IH^\bullet_c(S^F;\cL^F).\]
\end{theorem}
\begin{proof} Consider the diagram
    \[\xymatrix{\{\o_F\}\times \{\o_F\} \ar[r]^{\hat{q}}\ar[d]^{\Theta'''_F} &  \{\o_F\}\times S^F \ar[r]^{\hat{p}}\ar[d]^{\Theta''_F} & Y^\aff_F \times S^F \ar[d]^{\Theta'_F}\\
    \{\o_F\} \ar[r]^q & S^F \ar[r]^p & Y \\
                },\]
where $p$, $q$, $\hat{p}$, $\hat{q}$ are the inclusions and the first two vertical maps are restrictions of $\Theta'_F$.  

Since $\IC(Y;\cL)|_{S^F}$ is constructible with respect to the fine stratification, which is conical with respect to the $\C^*$ action, the contracting lemma gives an isomorphism 
\[\HH^\bullet_c(\IC(Y;\cL)|_{S^F}) \cong \HH^\bullet(q^!p^*\IC(Y;\cL)).\]
Since $\Theta'''_F$ is an isomorphism this is isomorphic to 
\begin{align*}
      \HH^\bullet((\Theta'''_F)^!q^!p^*\IC(Y;\cL)) & \cong \HH^\bullet(\hat{q}^!(\Theta''_F)^!p^*\IC(Y;\cL)) \\
      & \cong \HH^\bullet(\hat{q}^!(\Theta''_F)^*p^*\IC(Y;\cL)) \\
      & \cong \HH^\bullet(\hat{q}^!\hat{p}^*(\Theta'_F)^*\IC(Y;\cL))\\
      & \cong \HH^\bullet(\hat{q}^!\hat{p}^*(\IC(Y^\aff_F;\cL_F)\boxtimes \IC(S^F;\cL^F)),
\end{align*}
where $(\Theta''_F)^* = (\Theta''_F)^!$ because $\Theta''_F$ is an open inclusion, and the last isomorphism is Corollary \ref{cor:local system tensor}.
Using the compatibility of external tensor products with $*$ and $!$ pullback (\cite[Propositions 1.4.21, 2.9.7]{Achar}), if $\bar{p}\colon \{\o_\varnothing\} \to Y_F^\aff$, $\bar{q}\colon \{\o_F\}\to S^F$ are the inclusions, we see that this is isomorphic to 
\begin{align*}
    \HH^\bullet((\bar{p}^*\IC(Y^\aff_F;\cL_F))\boxtimes (\bar{q}^!\IC(S^F;\cL^F))) & \cong \HH^\bullet(\bar{p}^*\IC(Y^\aff_F;\cL_F)) \otimes \HH^\bullet(\bar{q}^!\IC(S^F;\cL^F)) \\
    & \cong \HH^\bullet(\IC(Y^\aff_F;\cL_F)) \otimes \HH^\bullet_c(\IC(S^F;\cL^F)) \\
    &\cong \IH^\bullet(Y^\aff_F;\cL_F) \otimes \IH^\bullet_c(S^F;\cL^F),
\end{align*}
using the contracting lemma twice.
\end{proof}

\subsection{Recursive computation of twisted IH}

Now we are able to put together the ingredients to give a recursive algorithm to compute $\IH(Y;\cL)$, so long as it is known how to compute $\IH_c(S^F;\cL^F)$ for all $F$.

Recall from the introduction that we define $A_{V,\cL}(v)$,
$Z_{V,\cL}(v)$, and $P_{V,\cL}(v)$ to be the Poincar\'e polynomials in $v = t^{1/2}$ of $\IH^\bullet_c(V;\cL)$, $\IH^\bullet(Y;\cL)$, and $\HH^\bullet(\IC(Y;\cL)|_{S^\varnothing}) \cong \IH^\bullet(Y^\aff;\cL)$ respectively.  Combining Theorems \ref{thm:splitting} and \ref{thm:local tensor} gives the following result, which was stated as Theorem \ref{thm:Intro main thm} in the introduction.
\begin{theorem}\label{thm:decomposition}
    If all of the monodromies of $\cL$ are roots of unity, then
    \begin{equation}\label{eqn:decomposition}
        Z_{V,\cL}(v) = \sum_{F\in \L(M)} A_{V^F,\cL^F}(v)P_{V_F,\cL_F}(v).
    \end{equation}
\end{theorem}
The second key ingredient to the computation is Poincar\'e duality.  When the coefficients are taken in the constant local system, intersection cohomology of a complete variety is dually paired with itself, so its Poincar\'e polynomial is palindromic.  With coefficients in a non-trivial local system $\cL$, intersection cohomology is dually paired with intersection cohomology of the \emph{dual} local system $\cL^\vee$.  For this reason, we need to make further assumptions, either on the local system or on the arrangement.

\begin{lemma}\label{lem:duality}
    Suppose that either
    \begin{enumerate}
        \item the monodromies $\alpha_\cL(D)$ of $\cL$ are all in $\{+1,-1\}$, or
        \item the subspace $V\subset \C^E$ is defined over $\R$.
    \end{enumerate}
    Then for all $k$ we have 
    \[\IH^k(Y,\cL) \cong \IH^{2d-k}(Y, \cL),\]
    and so $Z_{V,\cL}(v) = v^{2d}Z_{V,\cL}(v^{-1})$.
\end{lemma}
\begin{proof}
    In the case (1) the result follows immediately from the fact that $\cL\cong \cL^\vee$ when the monodromies are all in $\{+1,-1\}$.  In the case (2), we consider the map $c\colon \C^E \to \C^E$ which is conjugation on each coordinate.  Since $V$ is defined over $\R$, we have $c(V) = V$, and $c$ induces an automorphism of $Y$, which we also denote by $c$.  The map $c$ sends a loop around a coordinate hyperplane to the inverse loop, so we have an isomorphism $c^*\cL \cong \cL^\vee$.
    So we have
    \[\IH^k(Y,\cL) \cong \IH^{2d-k}(Y,\cL^\vee) \cong \IH^{2d-k}(Y, \cL),\]
    where the first isomorphism is Poincar\'e duality and the second is induced by $c$.
\end{proof}
Now suppose that $V$ and $\cL$ satisfy the hypotheses of both Theorem \ref{thm:decomposition} and Lemma \ref{lem:duality}, so either all monodromies are $\pm 1$ or all monodromies are roots of unity and $V$ is defined over $\R$.  Then we obtain our recursive calculation of $P_{V,\cL}(v)$ and $Z_{V,\cL}(v)$ as follows.  Assume that we know the polynomials $A_{V^F,\cL^F}(v)$ and $P_{V_F,\cL_F}(v)$ for all flats $F\ne \varnothing$.  Define the \textbf{restricted Z-polynomial}
\[Z'_{V,\cL}(v) := \sum_{F \in \L(M) \setminus \{\varnothing\}} A_{V^F,\cL^F}(v)P_{V_F,\cL_F}(v).\]
We know that $A_{V^\varnothing,\cL^\varnothing}(v) = 1$, since $V^\varnothing$ is a point.  From the degree restrictions on stalks of intersection cohomology, it follows that $P_{V,\cL}(v)$ is the unique polynomial of degree strictly less than $d = \rk M = \dim_\C V$ such that
\[Z_{V,\cL}(v) = Z'_{V,\cL}(v)+P_{V,\cL}(v)\]
satisfies $Z_{V,\cL}(v) = v^{2d}Z_{V,\cL}(v^{-1})$.  In other words, for $k<d$ the coefficient of $v^k$ in $P_{V,\cL}(v)$ is given by
\begin{equation}\label{eqn:inductive formula}
  [v^k]P_{V,\cL}(v) = [v^{2d-k}]Z'_{V,\cL}(v) - [v^k]Z'_{V,\cL}(v).  
\end{equation}
Note that by Corollary \ref{cor:local system tensor}, if the pair $(V,\cL)$ satisfies the hypotheses of Theorem \ref{thm:decomposition} and Lemma \ref{lem:duality}, then so do $(V^F,\cL^F)$ and $(V_F,\cL_F)$ for any flat $F$.  As a result, if $A_{V^F,\cL^F}(v)$ is known for all $F$, then equation \eqref{eqn:inductive formula} gives a recursive formula computing $P_{V,\cL}(v)$ and $Z_{V,\cL}(v)$.

\section{Calculations}
In this section we present the calculation of the intersection cohomology polynomials $Z_{V,\cL}(v)$ and $P_{V,\cL}(v)$ in some explicit examples.

\subsection{Codimension one}
The first example we will consider is where $E = \{1,\dots, n\}$ and $V = V_n$ has codimension one in $\C^E$, for $n\ge 3$.  Since we are assuming that $V$ is not contained in any coordinate hyperplane, this means that
\[V = \{x\in \C^n \mid a_1x_1 + \dots + a_nx_n = 0\}\]
for nonzero constants $a_1,\dots, a_n$.  Without loss of generality we can assume that $a_i = 1$ for all $i$.  This is because the map $(x_1,\dots,x_n)\mapsto (a_1^{-1}x_1,\dots,a_n^{-1}x_n)$ extends to an automorphism of $(\CP^1)^n$, and so restricts to an isomorphism $Y(V) \cong Y(V')$, where $V' = \{x\in \C^n \mid \sum x_i = 0\}$.

Take integers $k,\ell\ge 0$ with $k + \ell = n$, and let $\cL_{k,\ell}$ be the rank one local system on $U = S_\varnothing$ with monodromy $+1$ around $k$ of the hyperplanes and $-1$ around the remaining $\ell$ hyperplanes.  Without loss of generality let us assume that the monodromy is $+1$ around the hyperplanes indexed by $1,\dots,k$ and $-1$ around the remaining hyperplanes.  To simplify our notation, we put
\[A_{k,\ell} = A_{V_n,\cL_{k,\ell}}(v), \;\; P_{k,\ell} = P_{V_n,\cL_{k,\ell}}(v), \;\; Z_{k,\ell} = Z_{V_n,\cL_{k,\ell}}(v).\]

\begin{remark}\label{rmk:cod 1 convention}
   We have restricted to $n = k+\ell \ge 3$ because when $n =2$ we have $\dim V = 1$ and the two hyperplanes in the arrangement coincide, since it is central.  When $k+\ell = 2$ it will be convenient to define $\cL_{k,\ell}$ to be the local system whose monodromy around the unique hyperplane is $(-1)^\ell$, so $\cL_{2,0} = \cL_{0,2}$ is the trivial local system on $U \cong \C^*$ and $\cL_{1,1}$ is the local system with monodromy $-1$.  With this convention we have $P_{2,0} = P_{0,2} = 1$, $Z_{0,2} = Z_{2,0} = v^2+1$ and $P_{1,1} = Z_{1,1}=0$.
\end{remark}

Then Proposition \ref{prop:generic central IH(V)} gives the following formula for $\IH(V,\cL_{k,\ell})$.
\begin{lemma}\label{lem:cod 1 A-polynomial}
    When $k+\ell \ge 2$, we have 
    \[A_{k,\ell} = \begin{cases}
         v^{2(k-1)} & \mbox{if}\; \ell = 0,\\
         v^\ell & \mbox{if}\; k = 0 \; \mbox{and}\; \ell\;\mbox{is even},\\
         0 & \mbox{otherwise}.
    \end{cases}\]
\end{lemma}
\begin{proof}
    In the notation of Proposition \ref{prop:generic central IH(V)}, we have $d = k+\ell-1$ and $a = (-1)^\ell$.  
\end{proof}

Let us work out what the terms of Theorem \ref{thm:decomposition} are in this situation.
The matroid $M = M_n$ of $V_n$ is the uniform matroid of rank $n-1$ on $[n]=\{1,\dots,n\}$, so the lattice of flats $\L(M)$ contains all subsets of $[n]$ except those of size $n-1$.  For a proper flat $F$, the restriction $M^F$ is the Boolean matroid on $F$, and $\alpha_{\cL^F}$ is the restriction of $\alpha_\cL$ to $F$, so 
$$A_{V^F,(\cL_{k,\ell})^F}(v) = 
\begin{cases}
    v^{2|F|} & F \subset [k]\\
    0 & F\not\subset [k].
\end{cases}$$    
If $|F|<n-2$, the localization $M_F$ is a uniform matroid of rank $n-1-|F|$ on $[n] \setminus F$, and if in addition $F \subset [k]$ the local system $(\cL_{k,\ell})^F$ will have $k-|F|$ monodromies equal to $+1$ and $\ell$ equal to $-1$, which gives $P_{V_F,(\cL_{k,\ell})_F}(v) = P_{k-|F|,\ell}(v)$.
Note that this even holds when $|F| = n-2$ if we follow the convention of Remark \ref{rmk:cod 1 convention}, because the monodromy around the unique hyperplane for $V_F$ is the product of $\alpha_{\cL_{k,\ell}}(j)$ for $j\in [n]\setminus F$, by Corollary \ref{cor:local system tensor}. 
Finally, for the maximal flat $F = [n]$ we have $M^F = M$ and $M_F$ is the trivial matroid, so $A_{V^F,(\cL_{k,\ell})^F}(v) = A_{k,\ell}$ and $P_{V_F,(\cL_{k,\ell})_F}(v) = 1$.

When $\ell \ge 2$, so $k \le n-2$, all subsets of $[k]$ are flats, and the formula of Theorem \ref{thm:decomposition} becomes
\begin{equation}\label{eqn:cod 1 recursion}
    Z_{k,\ell} = A_{k,\ell}+\sum_{j=0}^k \binom{k}{j} v^{2j}P_{k-j,\ell}.
\end{equation}
The cases $\ell=0$ and $\ell=1$ are slightly different, because the subsets of size $n-1$ are not flats.  But if we define $P_{0,1}=P_{1,0}=P_{0,0}=0$, then the same formula is valid in all cases (still requiring $k+\ell \ge 2$).
For inductive computations of $Z_{k,\ell}$ and $P_{k,\ell}$ we will use the restricted $Z$-polynomial $Z'_{k,\ell}$, which is given by the same sum, but with the summand $j=0$ omitted.

We begin our calculations by considering the case $k=0$, so the monodromy around each hyperplane is $-1$.
\begin{proposition}\label{prop:all -1 monodromy}
    For any $\ell\ge 2$ we have
    \[P_{0,\ell} = 
    \begin{cases}
        v^{\ell-2} & \text{$\ell$ even}\\
        0 & \text{$\ell$ odd},
    \end{cases}\]
    \[Z_{0,\ell}= 
    \begin{cases}
        v^{\ell-2}+v^\ell & \text{ $\ell$ even}\\
        0 & \text{$\ell$ odd}.
    \end{cases}\]
\end{proposition}
\begin{proof}
    The case $\ell=2$ is covered by the convention of Remark \ref{rmk:cod 1 convention}.  Now assume that $\ell > 0$.
    Since $k=0$ the equation \eqref{eqn:cod 1 recursion} becomes $Z_{0,\ell} = A_{0,\ell} + P_{0,\ell}$, so by Lemma \ref{lem:cod 1 A-polynomial}, the restricted sum is $$Z'_{0,\ell} = A_{0,\ell} = \begin{cases}
        v^\ell & \text{if $\ell$ is even}\\
        0 & \text{if $\ell$ is odd}.
    \end{cases}$$
    Since $d=\dim(V)=n-1=\ell-1$, the result follows immediately from \eqref{eqn:inductive formula}.
\end{proof}

Next, let us consider the smallest case not covered by the above computations, namely $k=1$, $\ell=2$.  The restricted $Z$-polynomial is
\[Z'_{1,2} = A_{1,2} + \binom 11 v^2P_{0,2} = v^2,\]
since Lemma \ref{lem:cod 1 A-polynomial} gives $A_{1,2}=0$.  This polynomial is already palindromic: $Z'_{1,2}(v) = v^{4}Z'_{1,2}(v^{-1})$.  Thus we have
\[P_{1,2}(v) = 0, \;\; Z_{1,2}(v) = v^2.\]

\begin{theorem}\label{thm:codim 1 shift}
    If $k+\ell \ge 2$, then we have
    \[P_{k,\ell+2} = v^2P_{k,\ell}
    \;\;\text{and}\;\;
    Z_{k,\ell+2} = v^2Z_{k,\ell}.\]
    When $\ell$ is odd all of these polynomials vanish.
\end{theorem}
\begin{remark}
    With our definitions of $P_{1,0}$ and $P_{0,1}$, the first equation holds even when $k+\ell = 1$; this will be the base case in some of our inductions.  We do not make a definition of the $Z$-polynomial in those cases, however.
\end{remark}
\begin{proof}
    When $k=0$ the result follows from Proposition \ref{prop:all -1 monodromy}.  
    Next, let us show that $P_{k,\ell}$ vanishes when $\ell$ is odd (this also follows from Proposition \ref{prop:total monodromy not one}).  We use induction on $k$.  The base case is $P_{0,1} = 0$.  When $k>0$ the restricted $Z$-polynomial is
    \[Z'_{k,\ell} = A_{k,\ell}+\sum_{j=1}^k \binom kj v^{2j}P_{k-j,\ell}.\]
    We have $A_{k,\ell}=0$ by Lemma \ref{lem:cod 1 A-polynomial} and $P_{k-j,\ell}=0$ for $j >0$ by the inductive hypothesis.  It follows that $Z'_{k,\ell}=0$, so $P_{k,\ell}=0$, and so we also have $Z_{k,\ell} = Z'_{k,\ell}+P_{k,\ell}=0$.     
    
    So suppose that $k > 0$ and $\ell$ is even. The proof will be by induction on $k$.  
    It is enough to show that $Z'_{k,\ell+2} = v^2 Z'_{k,\ell}$, because then setting $Z = Z'_{k,\ell+2} + v^2P_{k,\ell}$ we have 
    \begin{align*}
        Z(v) & = v^2Z'_{k,\ell} + v^2P_{k,\ell} = v^2 Z_{k,\ell}(v) \\
        & = v^2v^{2(k+\ell-1)}Z_{k,\ell}(v^{-1}) \\
        & = v^{2(k+\ell+1)}v^{-2}Z_{k,\ell}(v^{-1}) = v^{2(k+\ell+1)}Z(v^{-1}),
    \end{align*}
    and $\deg v^2P_{k,\ell} = 2+\deg P_{k,\ell} < k+\ell+1 = \rk M_{k,\ell+2}$.  That means that $P_{k,\ell+2} = v^2P_{k,\ell}$, which in turn implies that \[Z_{k,\ell+2} = Z'_{k,\ell+2} + P_{k,\ell+2}= v^2Z'_{k,\ell} + v^2P_{k,\ell} = v^2Z_{k,\ell}.\]

    The cases $\ell=0$ and $\ell \ge 2$ are slightly different.  Let us first consider $\ell \ge 2$.  We use induction on $k$; the case $k=0$ has already been considered.  For $k\ge 1$ we have
    \begin{align*}
        Z'_{k,\ell+2} & = A_{k,\ell+2} + \sum_{j=1}^k \binom kj v^{2j}P_{k-j,\ell+2}\\
                    & = 0 + \sum_{j=1}^k \binom kj v^{2j}v^2P_{k-j,\ell}\\
                    & = v^2Z'_{k,\ell}.
    \end{align*}
    Here we use the fact that $A_{k,\ell+2} = A_{k,\ell}=0$ and the inductive hypothesis.

    If $\ell=0$ the base case is $k=1$, where the result holds by our definition $P_{1,0}=0$ and the computation $P_{1,2}=0$.  For $k>1$ we have $A_{k,0} = v^{2(k-1)}$ and $A_{k,2} =0$, so we get
    \begin{align*}
        Z'_{k,2} & = A_{k,2} + \sum_{j=1}^k \binom kj v^{2j}P_{k-j,2}\\
                    & = 0 + v^{2k} + \sum_{j=1}^{k-1} \binom kj v^{2j}v^2P_{k-j,0}\\
                    & = v^2A_{k,0}+\sum_{j=1}^{k} \binom kj v^{2j}v^2P_{k-j,0}\\
                    &= Z'_{k,0}.
    \end{align*}
    Here the third equality uses our convention $P_{0,0}=0$.  This completes the proof.
\end{proof}
When $k \ge 2$, the polynomials $P_{k,0}(v)$ and $Z_{k,0}(v)$ represent the untwisted intersection cohomology of $Y$.  There are simple closed formulas for these:
\[P_{k,0}(v) = \sum_{i} \frac{v^{2i}}{i+1} \binom{k-i-2}{i}\binom{k}{i},\]
\[Z_{k,0}(v) = \sum_i  \frac{v^{2i}}{k} \binom{k}{i+1}\binom{k}{i}.\]
The first formula is \cite[Theorem 1.2]{PWY}, and the second is \cite[Proposition 4.9]{PXY}.  Note that for $k=1$ these formulas give $P_{1,0}(v) = 0$, agreeing with our definition of this polynomial, and $Z_{1,0}(v) = 1$, which makes Theorem \ref{thm:codim 1 shift} valid even in this extreme case.

Combining these results, we have the following description of $P_{k,\ell}$ and $Z_{k,\ell}$ for all $k+\ell\ge 2$.

\begin{theorem}\label{thm:complete cod 1 uniform} Take nonnegative integers $k,\ell$ with $k+\ell\ge 2$.
    \begin{itemize}
        \item If $\ell$ is odd then $P_{k,\ell}=Z_{k,\ell}=0$.
        \item If $\ell$ is even then $P_{0,\ell}=v^{\ell-2}$ and $Z_{0,\ell} = v^{\ell-2}+v^\ell$.
        \item If $\ell$ is even and $k > 0$ then 
\[P_{k,\ell}(v) = v^\ell\sum_{i} \frac{v^{2i}}{i+1} \binom{k-i-2}{i}\binom{k}{i},\]
\[Z_{k,\ell}(v) = v^\ell\sum_i  \frac{v^{2i}}{k} \binom{k}{i+1}\binom{k}{i}.\]
    \end{itemize}
\end{theorem}

\begin{remark}
    All of these polynomials only have even powers of $v$, meaning that the corresponding intersection cohomology groups vanish in odd degrees.  This is always true for the trivial local system for purity reasons, but it is not generally true when the local system is non-trivial, as examples in the next section will show.  
\end{remark}

\subsection{Generic central arrangements}
Next let us consider the situation where $V \subset\C^n$ has codimension $c>1$, but the arrangement is still generic central, or equivalently the matroid $M(V)$ is uniform of rank $n-c$ on $n$ elements.  Extending the notation of the previous section, define $A_{k,\ell,c}(v)$,
$P_{k,\ell,c}(v)$ and $Z_{k,\ell,c}(v)$ to be the Poincar\'e polynomials of 
$\IH^\bullet(V,\cL)$, $\IH^\bullet(Y^\aff,\cL)$ and $\IH^\bullet(Y,\cL)$, respectively, where $k+\ell = n$ and $\cL$ is a rank one local system with $k$ monodromies $+1$ and $\ell$ monodromies $-1$.  
This is justified because Proposition \ref{prop:generic central IH(V)}, Theorem \ref{thm:decomposition} and Lemma \ref{lem:duality}, imply that these polynomials do not depend on the particular choice of $V$.

To simplify notation, let $d = \dim V = k+\ell-c$.  Since our arrangement is generic central, the $A$-polynomial is given by Proposition \ref{prop:generic central IH(V)}.
\begin{lemma}\label{lem:generic central A-polynomial}
    If $k+\ell > c$, we have
    \[A_{k,\ell,c} = \begin{cases}
         v^{2(k-c)} &  \ell = 0,\\
         0 & \ell \;\mbox{odd or}\; \ell > 0\; \mbox{and}\; k \ge c,\\
         \binom{\ell-2}{d-1}v^{d+1} & \mbox{otherwise}.
    \end{cases}\]
\end{lemma}
Unlike the case when $V$ has codimension $1$, this polynomial can have odd degree, which in turn means that $P_{k,\ell,c}(v)$ and $Z_{k,\ell,c}(v)$ can have terms of odd degree.  For instance, we have
\[P_{4,2,2}(v) = 4v^2,\;P_{4,4,2}(v) = 2v^3+4v^4+4v^6.\]
This example also shows that there is no pattern as simple as Theorem \ref{thm:codim 1 shift} relating $P_{k,\ell,c}$ and $P_{k,\ell+2,c}$.

\begin{theorem}\label{thm:general codim, 2 relevant hyperplanes}
    For all $k > c$, we have 
    \[P_{k,2,c} = \binom{k}{c-1}v^2 P_{k-c+1,0,1} = \binom{k}{c-1}\sum_{i} \frac{v^{2(i+1)}}{i+1} \binom{k-c-i-1}{i}\binom{k-c+1}{i}\]
    and
    \[Z_{k,2,c} = \binom{k}{c-1}v^2 Z_{k-c+1,0,1} = \binom{k}{c-1}\sum_{i}
    \frac{v^{2(i+1)}}{k} \binom{k-c+1}{i+1}\binom{k-c+1}{i}\]
\end{theorem}
\begin{proof}
    By arguments analogous to the ones which produced the formula \eqref{eqn:cod 1 recursion}, we have
    \begin{equation}\label{eqn:generic central recursion}
      Z'_{k,2,c}  = A_{k,2,c} + \sum_{j=1}^{k-c+1} \binom{k}{j} v^{2j}P_{k-j,2,c}  
    \end{equation}
    for any $k \ge c$.  Here $P_{c-1,2,c} = 1$, since the normal slice to a rank $k-c+1$ flat $F$ is one dimensional, hence an affine line, with monodromy $(-1)^2 = 1$ around the unique hyperplane.

    The case $k=c$ does not satisfy the statement of the theorem, but we need to calculate it to start the induction.  In this case we have $d = \dim V = c+2-c = 2$,
    so we have a two dimensional arrangement with $c+2$ hyperplanes and a local system with trivial monodromy around $c$ of them and monodromy $-1$ around the other two.   
    This computation is analogous to the computation of $P_{1,2}$ in the previous section.  We have $A_{c,2,c}=0$ and
    \[Z'_{c,2,c} = A_{c,2,c} + cP_{c-1,2,c} = cv^2,\]
    which is already palindromic, so $P_{c,2,c} = 0$.
    
    Now we prove the theorem by induction on $k$.  If $k = c+1$, then $d = k+2-c = 3$.
    Since we have $P_{c,2,c}=0$ and Lemma \ref{lem:generic central A-polynomial} gives $A_{c+1,2,c} = 0$, \eqref{eqn:generic central recursion} becomes
    \[Z'_{c+1,2,c} = A_{c+1,2,c} + \binom{c+1}{2}v^4P_{c-1,2,c} = \binom{c+1}{2}v^4.\]
    This implies that $P_{c+1,2,c} = \binom{c+1}{2}v^2 = \binom{c+1}{c-1}v^2P_{2,0,1}$, so the result holds in this case.

    Now take $k > c+1$ and assume our result holds for smaller $k$.  Using the inductive hypothesis and the fact that $P_{c-1,2,c} = 1$ and $P_{c,2,c} = 0$, we have
    \[Z'_{k,2,c} = A_{k,2,c} + \binom{k}{k-c+1}v^{2(k-c)}v^2 + \sum_{j=1}^{k-c-1} \binom{k}{j}v^{2j}\binom{k-j}{c-1}v^2P_{k-j-c+1,0,1}.\]
    Lemma \ref{lem:generic central A-polynomial} gives $A_{k,2,c} = 0$, and rearranging using standard binomial identities gives
    \[Z'_{k,2,c} = \binom{k}{c-1}v^2 \left[v^{2(k-c)} + \sum_{j=1}^{k-c-1}\binom{k-c+1}{j}v^{2j}P_{k-c-j+1,0,1}\right] \]
    The expression in the brackets is $Z'_{k-c+1,0,1}$, and an argument similar to the proof of Theorem \ref{thm:codim 1 shift} completes the proof.
\end{proof}

\begin{proposition}
    Suppose that $\ell > c$ and $\ell$ is even.  Then $P_{k,\ell,c}$ and $Z_{k,\ell,c}$ are divisible by $v^m$ and $\deg Z_{k,\ell,c} \le 2(k+\ell-c)-m$, where 
    \[m = \min(\ell - c + k -1, \ell - c + 1).\]
\end{proposition}
\begin{remark}
    In the next section we will show that $P_{k,\ell,c}$ and $Z_{k,\ell,c}$ vanish when $\ell$ is odd.
\end{remark}
\begin{proof}
    The last statement can be rewritten \[\deg Z_{k,\ell,c} \le M := \max(k+\ell-c+1,2k+\ell-c-1).\]
    Since $\ell > c$, all subsets of the monodromy $1$ hyperplanes are flats, so we have
    \[Z_{k,\ell,c} = A_{k,\ell,c} + \sum_{j=0}^k \binom{k}{j} v^{2j}P_{k-j,\ell,c}.\]
    Since $\ell > c > 0$, the degree of $A_{k,\ell,c}$ is $k+\ell -c +1$.  The degree of the summand indexed by $j$ is
    \[2j + \deg P_{k-j,\ell,c} < 2j + k-j+\ell - c \le 2k+\ell-c.\]
    Putting these statements together shows that the degree of $Z_{k,\ell,c}$ is at most $M$.  Then, since 
    \[Z_{k,\ell,c}(v) = v^{2(k+\ell-c)}Z_{k,\ell,c}(v^{-1}),\]
    it follows that $Z_{k,\ell,c}$ is divisible by $v^{2(k+\ell-c) - M} = v^m$.  
\end{proof}

\subsection{Nontrivial total monodromy}
In the last two sections we present two results which hold for the arrangement Schubert variety associated to an arbitrary $V$, provided that the local system $\cL$ satisfies suitable conditions.   These conditions will ensure that either Lemma \ref{lem:total monodromy} or Corollary \ref{cor:one essential coloop} allows the calculation of all of the necessary polynomials $A_{V^F,\cL^F}(v)$.
Throughout this section we assume that the hypotheses of Theorem \ref{thm:splitting} and Lemma \ref{lem:duality} hold, so either all monodromies $\alpha_\cL(D)$ are $\pm 1$ or they are all roots of unity and $V$ is defined over $\R$.

Define $a(\cL) := \prod_{D\in \L^1(M)} \alpha_\cL(D)$.
\begin{proposition}\label{prop:total monodromy not one}
    If $a(\cL) \ne 1$, then $P_{V,\cL}(v)$ and $Z_{V,\cL}(v)$ both vanish.
\end{proposition}
\begin{proof}
    We use induction on $d = \dim V =\rk M$.  The base case is $d = 0$, which is vacuously true since there are no hyperplanes and so $a(\cL) = 1$.
    
    For $d>0$ look at
    \[Z'_{V,\cL}(v) = \sum_{F\in \cL(M)\setminus\{\varnothing\}} A_{V^F,\cL^F}(v)P_{V_F,\cL_F}(v).\]
    For $F = E$ the summand is $A_{V,\cL}(v)$, which vanishes by Lemma \ref{lem:total monodromy}.  For a proper nonempty flat $F$, we have $a(\cL) = a(\cL^F)a(\cL_F)$, so  $a(\cL^F)$ and $a(\cL_F)$ cannot both be $1$.  If $a(\cL^F) \ne 1$ we have $A_{V^F,\cL^F}(v) = 0$ by Lemma \ref{lem:total monodromy}, while if $a(\cL_F)\ne 1$ we have
    $P_{V_F,\cL_F}(v) = 0$ by the induction hypothesis.  So we have $Z'_{V,\cL}(v) = 0$, which implies the result.
\end{proof}

\subsection{Amenable local systems}
    For our final general result, consider a rank $1$ local system $\cL$ on the arrangement complement $U = S_\varnothing$.  The recursive computation of $P_{V,\cL}(v)$ and $Z_{V,\cL}(v)$ via Theorem \ref{thm:decomposition} and Lemma \ref{lem:duality} involves computing $A_{V_F^G,\cL_F^G}(v)$ for all pairs of flats $F\le G$.  Let $\alpha^G_F = \alpha_{\cL^G_F} \colon \L^1(M^G_F) \to \C^\times$ be the monodromy function of $\cL^G_F$.  Its support is contained in $(\supp \alpha)\cap (G\setminus F)$ but may be smaller, because a flat of $M^G_F$ can contain more than one flat of $M$, and the monodromies of those flats can multiply to $1$.
\begin{definition}
    We say $\cL$ is \textbf{amenable} if for all $F\le G$, the restriction of $M^G_F$ to $\supp \alpha^G_F$ has Boolean simplification.  
\end{definition}
The significance of this definition is the following.  If $\cL$ is amenable, then for all $F\le G$, either $\alpha^G_F = 0$, so $\cL^G_F$ is a trivial local system and 
$A_{V^G_F,\cL^G_F}(v) = v^{2(\rk G - \rk F)}$, or else the arrangement in $V^G_F$ obtained by removing all hyperplanes with trivial monodromy has normal crossings, so 
$A_{V^G_G,\cL^G_F}(v) = 0$ by Corollary \ref{cor:one essential coloop}.

The condition of amenability is matroidal, meaning that it can be determined from the pair $(M,\alpha) = (M(V),\alpha_\cL)$.  Furthermore, to check the condition on all pairs $F\le G$ is it enough to consider $G  = E$, by the following easy result.
\begin{lemma}
    The local system $\cL$ is amenable if and only if for all $F\in \L(M)$, the restriction of $M_F$ to $\supp \alpha_F$ has Boolean simplification.
\end{lemma}
\begin{proof}
    Since $M^G_F$ is the restriction of $M_F$ to the flat $G \setminus F \in \L^1(M_F)$ corresponding to $G$, and $\alpha^G_F$ is the restriction of $\alpha_F$ to $\L^1(M^G_F)$, the result follows from the fact that any restriction of a Boolean matroid is Boolean.
\end{proof}

We let 
\[R(M,\alpha) = \{G\in \L(M) \mid \alpha|_{\L^1(M^G)} \equiv 0\}.\]
Elements of $R(M,\alpha)$ are called \textbf{relevant} flats for $(V,\cL)$. 
\begin{theorem}\label{thm:amenable}
    If $\cL$ is an amenable local system on $U$, the polynomials $P_{V,\cL}(v)$ and $Z_{V,\cL}(v)$ lie in $\N[v^2]$.  They are equal to the polynomials $P_{M,\alpha}(v)$, $Z_{M,\alpha}(v)$ which are uniquely determined by $(M,\alpha)$ via the properties:
    \begin{itemize}
        \item $P_{M,\alpha}(v) = 1$ if $\rk M =0$
        \item $Z_{M,\alpha}(v) = v^{2\rk M}Z_{M,\alpha}(v^{-1})$
        \item $\deg P_{M,\alpha}(v) < \rk M$ if $\rk M > 0$, and
        \item $Z_{M,\alpha}(v) = \sum_{G \in R(M,\alpha)} v^{2\rk G}P_{M_G,\alpha_G}(v)$.
    \end{itemize}
\end{theorem}
\begin{proof}
    Note that we always have $\varnothing\in R(M,\alpha)$, so $P_{M,\alpha}(v)$ always appears as a summand in $Z_{M,\alpha}(v)$.
    
    For any flat $G\in \L(M)$, either $G\in R(M,\alpha)$, in which case the local system $\cL^G$ is trivial and $A_{V^G,\cL^G}(v) = v^{2\rk G}$, or else at least one hyperplane in $V^G$ has non-trivial monodromy, and the set of such hyperplanes has normal crossings, so $A_{V^G,\cL^G}(v) = 0$ by Corollary \ref{cor:one essential coloop}.  Theorem \ref{thm:decomposition} thus implies that 
    \[Z_{V,\cL}(v) = \sum_{G\in R(M,\alpha)} v^{2\rk G}P_{V_G,\cL_G}(v).\]
    But $\cL_G$ is clearly amenable, so inductively we have $P_{V_G,\cL_G}(v) = P_{M_G,\alpha_G}(v)$ for $\rk G > 0$.  The fact that $P_{V,\cL}(v) = P_{M,\alpha}(v)$ and 
    $Z_{V,\cL}(v) = Z_{M,\alpha}(v)$ now follows.

    The fact that these polynomials lie in $\Z[v^2]$ follows by induction on $\rk M$.  Their coefficients are nonnegative because they are dimensions of vector spaces.
\end{proof}
\begin{example}
    If $\cL$ has non-trivial monodromy around only two hyperplanes, then it is amenable.  This is because any matroid with two or fewer flats of rank one is Boolean.  For instance,  Theorem \ref{thm:amenable} gives another proof that the polynomials in Theorem \ref{thm:general codim, 2 relevant hyperplanes} lie in $\N[v^2]$.

    For an example which goes beyond the case of a generic central arrangement, consider the image of the map $f\colon \C^n \to \C^{\binom{n}{2}}$ whose coordinate functions are
    \[f_{ij}(z_1,\dots, z_n) = z_i-z_j, \, 1 \le i < j \le n.\]
    it is isomorphic to $\C^n/\C\cdot(1,\dots,1)$, and the induced hyperplane arrangement is the type $A_{n-1}$ braid arrangement.  The associated matroid is the braid matroid $B_n$, or in other words the graphic matroid of the complete graph $K_n$.  The ground set of this matroid is the set of edges $(i,j)$ of $K_n$.  The flats are in bijection with set partitions of $[n]$; the flat $F$ corresponding to a partition $[n] = S_1 \sqcup\dots \sqcup S_k$ is the edges in the union of complete graphs on the sets $S_i$.   The localization $(B_n)_F$ is isomorphic to $B_k$, while the restriction $(B_n)^F$ is isomorphic to $B_{|S_1|} \times \dots\times B_{|S_k|}$.

    We apply the algorithm of Theorem \ref{thm:amenable} to a local system where exactly two hyperplanes have monodromy $-1$ and all others have trivial monodromy.  Up to permuting the vertices of $K_n$ there are two essentially different local systems, depending on whether the corresponding two edges share a vertex or not.  First consider the case when the edges share a vertex.  Take the local system given by the function $\alpha_n^<\colon E(K_n) \to \{\pm 1\}$ sending edges $(a,b)$ and $(b,c)$ to $-1$ and all other edges to $1$.  In order for a flat $F$
    to be in $R(B_n,\alpha^<_n)$, the endpoints of these edges must lie in different parts of the corresponding partition, but $a$ and $c$ may or may not land in the same part.  If $a,b$ and $c$ are all in different parts, the localized monodromy function $(\alpha^<_n)_F$ is $\alpha^<_k$, while if $a$ and $b$ are in the same part the localized monodromy function is trivial.   The recursive calculation of $P_{B_n,\alpha^<_n}(v)$ of Theorem \ref{thm:amenable} thus involves knowing both $P_{B_k,\alpha^<_k}(v)$ and the untwisted Kazhdan-Lusztig polynomial $P_{B_k}(v)$ for $k<n$.

    A computer calculation results in the following polynomials, written as polynomials in $t = v^2$.
 \[  \begin{array}{|r|r|r|}
	\hline
	n & P_{B_n,\alpha^<_n} & Z_{B_n,\alpha^<_n} \\
	\hline
    \hline
	3 & 0 & t \\
	\hline
	4 & t & 2t^2+2t \\
	\hline
	5 & 3t & 4t^3+13t^2+4t \\
	\hline
	6 & 15t^2+7t & 8t^4+65t^3+65t^2+8t \\
	\hline
	7 & 139t^2 + 15t & 16t^5+295t^4+701t^3+295t^2+16t \\
	\hline
	8 & 735t^3+840t^2+31t & 32t^6+1277t^5+6265t^4+6265t^3+1277t^2+32t \\
	\hline
	\hline
\end{array}\]

The second case is when the edges with non-trivial monodromy do not share any vertices.  Take $a,b,c,d \in [n]$ distinct, and consider the monodromy function $\alpha^=_n$ sending $(a,b)$ and $(c,d)$ to $-1$ and all other edges to $1$.  The analysis in this case is more complicated, because the localized monodromy for a flat $F$ can be of the forms $\alpha^=_k$ or $\alpha^<_k$ or it can be trivial, depending on whether zero, one or two of the vertices of $(a,b)$ are in the same part of $F$ as a vertex of $(c,d)$.  A computer calculation results in the following polynomials. 

\[\begin{array}{|r|r|r|}
	\hline
	n & P_{B_n,\alpha^=_n} & Z_{B_n,\alpha^=_n} \\
	\hline
	\hline
	4 & 2t &  2t^2+2t \\
	\hline
	5 & 4t & 4t^3+14t^2+4t \\
	\hline
	6 & 22t^2+8t & 8t^4+72t^3+72t^2+8t \\
	\hline
	7 & 182t^2+16t & 16t^5+332t^4+806t^3+332t^2+16t \\
	\hline
	8 & 990t^3+1038t^2+32t & 32t^6+1452t^5+7322t^4+7322t^3+1452t^2+32t \\
	\hline
\end{array}
\]
\end{example}

\bibliography{refs}
\bibliographystyle{amsalpha}

\end{document}